\documentclass[11pt,a4paper]{article}
\usepackage{times}
\usepackage{amsmath,amsfonts,amstext,latexsym,amssymb,amsbsy,amsopn,amsthm,eucal,slashed,amstext,enumerate,accents}
\usepackage{mathrsfs}

\usepackage{cases}
\usepackage{color}
\usepackage{txfonts}
\usepackage{dsfont}
\usepackage{graphicx}   % for figures
\usepackage{comment}
\usepackage{scalerel,stackengine}
\stackMath
\newcommand\reallywidehat[1]{%
	\savestack{\tmpbox}{\stretchto{%
			\scaleto{%
				\scalerel*[\widthof{\ensuremath{#1}}]{\kern-.6pt\bigwedge\kern-.6pt}%
				{\rule[-\textheight/2]{1ex}{\textheight}}%WIDTH-LIMITED BIG WEDGE
			}{\textheight}%
		}{0.5ex}}%
	\stackon[1pt]{#1}{\tmpbox}%
}
\newcommand{\ip}[1]{\left\langle#1\right\rangle}

\usepackage[a4paper,textwidth=6.60in,textheight=9.75in,top=0.87in,
            headheight=0pt,headsep=0pt,footskip=25pt]{geometry}
\allowdisplaybreaks[4]
\usepackage[colorlinks,
linkcolor=blue,
anchorcolor=blue,
citecolor=blue,
]{hyperref}

\usepackage{enumitem,booktabs}
\usepackage{microtype}

\numberwithin{equation}{section}
\newcommand{\dd}{\mathrm d}
\DeclareMathOperator{\Ric}{Ric}
\DeclareMathOperator{\Div}{div}
\DeclareMathOperator{\tr}{tr}

\newtheorem{theorem}{Theorem}[section]
\newtheorem{lemma}[theorem]{Lemma}
\newtheorem{proposition}[theorem]{Proposition}
\newtheorem{corollary}{Corollary}[section]
\theoremstyle{definition}

\theoremstyle{remark}
\newtheorem{remark}{Remark}[section]

\hypersetup{pdftitle={Sharp gradient bounds and conformal curvature comparison for p-Laplace equations},urlcolor=blue}
\newcommand{\sech}{\operatorname{sech}}
\AtBeginDocument{%
 \setlength{\jot}{4.5pt}%
 \setlist[enumerate]{topsep=5pt,itemsep=2pt,parsep=0pt}%
 \setlength{\abovedisplayskip}{10.5pt plus 2pt minus 3pt}%
 \setlength{\belowdisplayskip}{10.5pt plus 2pt minus 3pt}%
 \setlength{\abovedisplayshortskip}{8pt plus 2pt minus 2pt}%
 \setlength{\belowdisplayshortskip}{9pt plus 2pt minus 2pt}}
\begin{document}
\title{\bf Sharp gradient bounds and conformal curvature
comparison for $p$-Laplace equations}
\author{Jian-Hua Hao \quad Yu-Zhao Wang\thanks{The research of Y.-Z. Wang
		was supported by the Fundamental Research Program
		of Shanxi Province (Grant No.~202303021211001).}
	}
\date{}
\maketitle
\vspace{-3em}

\begin{abstract}
	We establish sharp height and gradient bounds for positive solutions
	of a class of $p$-Laplace equations on complete manifolds with Ricci
	curvature bounded below. Equality in either bound at one point forces
	the manifold to be hyperbolic and the solution to be radial.
	For $1<p<n$, it suffices to test the local Cheng--Yau estimate on
	radial solutions in Euclidean balls. For conformal changes determined
	by the solution, we prove a sharp comparison for the normal component
	of the intermediate Schouten tensor along regular level sets.
	We also show that the extremal radial solution on hyperbolic space
	suffices to test both completeness and the curvature comparison.
\end{abstract}

\vspace{2mm}

\vspace{2mm}

\section{Introduction and main results}\label{intro}

In this paper, we study positive $C^1$ weak solutions of the $p$-Laplace equation
\begin{equation}\label{equation}
	-\Delta_p u=f(u),\qquad
	\Delta_p u=\Div\big(|\nabla u|^{p-2}\nabla u\big),\qquad 1<p<\infty,
\end{equation}
on a complete connected Riemannian manifold $(M^n,g)$ without boundary,
$n\ge2$. Choose $W$ so that $W'=-f$ on $(0,\infty)$. On a domain $\Omega\Subset M$, consider the energy
\begin{equation}\label{energy}
	\mathcal E(v)=\int_\Omega
	\left(\frac{1}{p}|\nabla v|^p+W(v)\right)\,\dd V .
\end{equation}
For a positive function $u\in C^1(\overline\Omega)$ and
$\xi\in C_c^\infty(\Omega)$, the first variation is
\[
	\left.\frac{\dd}{\dd t}\right|_{t=0}\mathcal E(u+t\xi)
	=\int_\Omega\left(|\nabla u|^{p-2}\ip{\nabla u,\nabla\xi}
	-f(u)\xi\right)\,\dd V .
\]
Thus $u$ is a critical point of \eqref{energy} under compactly
supported variations if and only if
\begin{equation}\label{weakform}
	\int_\Omega |\nabla u|^{p-2}\ip{\nabla u,\nabla\xi}\,\dd V
	=\int_\Omega f(u)\xi\,\dd V
	\qquad\text{for all }\xi\in C_c^\infty(\Omega).
\end{equation}
This is the weak formulation of \eqref{equation}.

In 1994, Caffarelli, Garofalo and Segala \cite{CGS} studied the more
general Euclidean functional obtained by replacing $|\nabla v|^p/p$
in \eqref{energy} with $\frac12\Phi(|\nabla v|^2)$.
For the corresponding $\Phi$-Laplace equations on Riemannian manifolds,
see \cite{AX,GZ,ShZ,WH}.

When $f\equiv0$ and $p=2$, \eqref{equation} reduces to $\Delta u=0$.
In 1975, Cheng and Yau \cite{CY} used the maximum principle to prove
the following logarithmic gradient estimate. If $u$ is positive and
harmonic on $B_{2R}(o)$, $R>0$, and on this ball
\begin{equation}\label{Ric}
	\Ric_g\ge -(n-1)K^2g,\qquad K\ge0,
\end{equation}
then
\begin{equation}\label{chengyau}
	\sup_{B_R(o)}\frac{|\nabla u|}{u}\le C(n)(R^{-1}+K).
\end{equation}
Integration from $o$ along minimizing geodesics yields the Harnack inequality
\[
	\sup_{B_R(o)}u\le \exp\big(2C(n)(1+KR)\big)\inf_{B_R(o)}u .
\]
For $K=0$, letting $R\to\infty$ recovers Yau's Liouville theorem
\cite{Yau} that every positive harmonic function on $M$ is constant.
For subsequent Cheng--Yau type estimates for elliptic equations by
the maximum principle and Nash--Moser iteration, see
\cite{HWY,HMW,HWW,ShZ,WZ,WZ26,WZZ}.

For $f\equiv0$ and $p>1$, the equation is
\[
	\Delta_pu=\Div(|\nabla u|^{p-2}\nabla u)=0 .
\]
In 2009, Kotschwar and Ni \cite[Theorem~1.1]{KN} used the change of
variables $v=-(p-1)\log u$, for which $\Delta_p v=|\nabla v|^p$.
Using the Bochner formula for the linearized operator, they proved that
if the sectional curvature is at least $-K^2$ on $B_{2R}(o)$, every
positive $p$-harmonic function there satisfies, for $0<\epsilon<1$,
\begin{equation}\label{knlocal}
	(1-\epsilon)(p-1)^2\sup_{B_R(o)}|\nabla\log u|^2
	\le (n-1)^2K^2+C(n,p,\epsilon)\frac{1+KR}{R^2}.
\end{equation}
Letting $R\to\infty$ and then $\epsilon\downarrow0$ gives
$|\nabla\log u|\le(n-1)K/(p-1)$ for an entire solution.
In 2011, Wang and Zhang \cite{WZ} used Moser iteration to obtain,
under the Ricci bound \eqref{Ric} on $B_{2R}(o)$,
\begin{equation}\label{WZestimate}
	\sup_{B_R(o)}|\nabla\log u|\le C(n,p)(R^{-1}+K).
\end{equation}

When $f(s)=\lambda s^{p-1}$, multiplication of a solution by a
positive constant preserves the equation
\[
	-\Delta_pu=\lambda u^{p-1}.
\]
In 2014, Sung and Wang \cite[Theorem~1.1 and Example~1.3]{SW} proved
that on a complete noncompact manifold satisfying \eqref{Ric} with
$K>0$, every positive solution with $0\le\lambda\le((n-1)K/p)^p$
satisfies the sharp estimate
\begin{equation}\label{harmonic}
	|\nabla\log u|\le\alpha_+,\qquad
	(p-1)\alpha_+^p-(n-1)K\alpha_+^{p-1}+\lambda=0,
\end{equation}
where $\alpha_+\in[(n-1)K/p,(n-1)K/(p-1)]$. On the warped product
\[
	(\mathbb R\times N^{n-1},\ \dd t^2+e^{2Kt}g_N),\qquad \Ric_N\ge0,
\]
with $N$ complete, $u=e^{-\alpha_+t}$ realizes equality. Their spectral
rigidity theorem \cite[Theorem~3.1]{SW} asserts that if $M$ has a
finite-volume end and
\[
	\lambda_{1,p}(M):=
	\inf_{0\ne\varphi\in C_c^\infty(M)}
	\frac{\int_M|\nabla\varphi|^p\,\dd V}{\int_M|\varphi|^p\,\dd V}
	=\left(\frac{(n-1)K}{p}\right)^p ,
\]
then $M$ is isometric to the above warped product with $N$ compact
and $\Ric_N\ge0$. More generally, for $n\ge3$ and
$1<p\le(n-1)^2/[2(n-2)]$, the same spectral equality implies that
$M$ is connected at infinity or splits as
$(\mathbb R\times N,\dd t^2+h(t)^2g_N)$ with $N$ compact.
Here $h(t)=e^{Kt}$ for $n\ge4$, while for $n=3$ one may also have
$h(t)=\cosh(Kt)$ \cite[Theorem~1.4]{SW}.

For a general source, the size of $|\nabla u|$ may depend on the
value of $u$ itself. A classical example is obtained by taking
$f(s)=-W'(s)$. In 1985, Modica \cite{Modica} proved that for
$W\in C^2(\mathbb R)$, $W\ge0$, a bounded entire solution satisfies
\[
	\Delta u=W'(u)\quad\text{in }\mathbb R^n
	\quad\Longrightarrow\quad \tfrac12|\nabla u|^2\le W(u).
\]
In 1994, Caffarelli, Garofalo and Segala \cite{CGS} proved that,
under their structural hypotheses, bounded entire solutions of
$\Div(\Phi'(|\nabla u|^2)\nabla u)=W'(u)$ satisfy
$t\Phi'(t)-\Phi(t)/2\le W(u)$ at $t=|\nabla u|^2$.
For $\Phi(t)=2t^{p/2}/p$ this gives
\[
	\Delta_pu=W'(u)\quad\Longrightarrow\quad
	\frac{p-1}{p}|\nabla u|^p\le W(u).
\]
For extensions to manifolds with nonnegative Ricci curvature see
\cite{AX,FV,GZ,RR}. In 2021, Farina and Oc\'ariz
\cite[Theorem~1]{FO} proved that for $p=2$ a bounded nonconstant
$C^3$ solution on such a complete manifold attaining equality at
one point forces an isometric splitting $M=N\times\mathbb R$.
Here $u(x,t)=\varphi(t)$, where $\varphi$ is strictly
monotone and $\varphi''=W'(\varphi)$.

For $f>0$ the potential $W(s)=\int_s^b f(t)\,\dd t$ is nonnegative
only for $s\le b$. A comparison in terms of $W(u)$ therefore requires
an upper bound $b$ for the solution.
The Lane--Emden equation illustrates the role of growth. Write
\begin{equation}\label{H}
	H(s)=\frac{f(s)}{s^{p-1}},\quad J(s)=\int_0^s f(t)\,\dd t,\quad
	p^*=\begin{cases}np/(n-p),&1<p<n,\\+\infty,&p\ge n.\end{cases}
\end{equation}
For $f(s)=s^q$ the equation becomes
\begin{equation}\label{leintro}
	-\Delta_pu=u^q,\qquad u>0 .
\end{equation}
In 1981, Gidas and Spruck \cite{GS} established a subcritical
Liouville theorem in Euclidean space for $p=2$. In 2002, Serrin and
Zou \cite{SZ} treated the quasilinear case. In 2024, He, Sun and
Wang \cite[Theorem~2.1]{HSW} showed that \eqref{leintro} admits no
positive entire weak solution on a complete manifold with $\Ric\ge0$
when $q<p^*-1$. At the endpoint $q=p^*-1$ with $1<p<n$, the geometry is determined by the equation. In 2026,
He, Sun and Wang \cite{HSWcrit} proved that the existence of a
positive entire weak solution of
\[
	-\Delta_p u=u^{p^*-1},\qquad \Ric\ge0,
\]
forces $M$ to be isometric to $\mathbb R^n$ and $u$ to be an
Aubin--Talenti function \cite{Aubin,Talenti}. In 2026, Zhang
\cite[Theorem~1.1 and Corollary~1.4]{Zhang} classified positive
weak solutions of
\[
	-\Delta_pu=u^{p^*-1}h(u)\quad\text{in }\mathbb R^n
\]
for continuous nonincreasing $h$ bounded above and away from zero.
In particular $h$ must be constant on the range of $u$. Monotonicity
of $h$ implies $sf(s)\le p^*J(s)$ by integration. Does this last
inequality force the critical power for bounded solutions on a manifold
with nonnegative Ricci curvature when $f$ is nondecreasing?

When $K>0$, positive entire solutions of \eqref{leintro} can occur
even in the subcritical range. In 2013, Bonforte, Gazzola, Grillo and
V\'azquez \cite{BGGV} described how the central value of a radial
solution of $-\Delta u=u^q$ on $\mathbb H^n_{-1}$ determines its
first zero and its decay when $1<q<(n+2)/(n-2)$, $n\ge3$.
In 2025, Dutta and Sandeep \cite{DS} proved existence and radial
symmetry in the finite-energy class for
\[
	-\Delta_pu=\lambda u^{p-1}+u^q\quad\text{on }\mathbb H^n_{-1},
	\qquad 1<p<n,\quad p-1<q<p^*-1,\quad
	0\le\lambda<\left(\frac{n-1}{p}\right)^p .
\]
For related results on hyperbolic space and model manifolds see
\cite{MS08,MS23}. The comparison of all positive solutions requires
estimates independent of their energy at infinity.

In 2024, He, Wang and Wei \cite{HWW} obtained the local estimate
\eqref{WZestimate}, with a constant also depending on $q$, for
$-\Delta_pu=au^q$ with $a>0$ and $q<(n+3)(p-1)/(n-1)$.
In 2024, He, Sun and Wang \cite[Theorems~2.4 and~2.5]{HSW} obtained
local and global logarithmic gradient estimates for \eqref{equation}.
For positive $f$ their differential condition reads
\[
	\frac{sf'(s)}{f(s)}\le\frac{(p-1)(n+1+2\delta_0)}{n-1},
	\qquad \delta_0<1 .
\]
For $f(s)=s^q$ this gives a smaller range of exponents than the
Liouville theorem. In 2026, Lu \cite{Lu} obtained simultaneous bounds
for the logarithmic gradient and the source throughout the subcritical
range when $p=2$. In the same year, Sun, Wang and Zhang
\cite[Theorem~1.6 and Corollary~1.12]{SWZ26} established such bounds
for all $p>1$. Under \eqref{Ric} on $M$, their estimates for positive
solutions of \eqref{leintro} on $B_{17R}(o)$ give
\[
	\sup_{B_R(o)}\big(|\nabla\log u|+u^{(q-p+1)/p}\big)
	\le C(n,p,q)(R^{-1}+K),\qquad q<p^*-1 .
\]
For $K=0$, letting $R\to\infty$ recovers the Liouville theorem
of He, Sun and Wang \cite{HSW}.
For the relation between local
bounds, rescaling and Liouville theorems see \cite{LZ,PQS,QS}.

A bound for $|\nabla\log u|$ gives the same constant at all values of
$u$. To retain the dependence on $u$, one can compare the gradient
with that of a one-dimensional solution. In 2014, Naber and Valtorta
\cite{NV} used such a comparison for $p$-eigenfunctions. In 2019,
Andrews and Xiong \cite{AX} developed a two-point method for
quasilinear equations. For a strictly monotone comparison function
$U$ the resulting inequality has the form
\begin{equation}\label{twopoint}
	|U^{-1}(u(x))-U^{-1}(u(y))|\le d_g(x,y).
\end{equation}
It gives $|\nabla u(x)|\le |U'(t)|$ when $U(t)=u(x)$.
For semilinear Dirichlet problems see also \cite{EGM}.

In 2026, Sun \cite[Theorems~1.1 and~1.2]{Sun} considered
\[
	-\Delta u=f(u)=\sum_{i=1}^m a_i u^{q_i},\qquad
	a_i>0,\quad\sum_{i=1}^m a_i=1,\quad
	1<q_-\le q_i\le q_+<p^*-1\quad(p=2).
\]
Under \eqref{Ric} on $B_{2R}(o)$, Sun proved
\[
	\sup_{B_R(o)}\left(|\nabla\log u|^2+\frac{f(u)}u\right)
	\le C(n,q_-,q_+)(R^{-2}+K^2).
\]
The admissible class in \cite[Section~2 and Theorem~3.2]{Sun}
also contains $f(s)=\int s^q\,\dd\mu(q)$ for finite positive measures
supported in a compact subinterval of $(1,p^*-1)$. For entire
solutions and $K>0$, Sun obtained sharp height and gradient bounds
by comparison with the radial solution of largest central value on
$\mathbb H^n_{-K^2}$. In particular, for
$f(s)=s^{1+2/(n-1)}$ the comparison in \cite[Proposition~3.10]{Sun}
takes the explicit form
\begin{equation}\label{introexample}
	-\Delta u=u^{1+2/(n-1)}
	\quad\Longrightarrow\quad
	|\nabla\log u|^2+\frac{n-1}{n}u^{2/(n-1)}
	\le(n-1)^2K^2 .
\end{equation}
Equality at one point determines the hyperbolic metric and
$U(r)=[n(n-1)K^2]^{(n-1)/2}\sech^{n-1}(Kr)$. Here
$-U'/U=(n-1)K\tanh(Kr)$ approaches the sharp logarithmic bound only
at infinity, although \eqref{introexample} is an equality at every radius.

Two distinct extrema occur in this example. At a prescribed height
the model realizes the largest possible gradient. The supremum of
the logarithmic gradient over all heights is approached only at
infinity. We ask which powers give rise to a finite maximizing radius
and whether the corresponding level set is unique.

For $p\ne2$, a distance cutoff in the linearized equation introduces
$\nabla^2 r(\nabla u,\nabla u)/|\nabla u|^2$, which a Ricci lower
bound alone does not control. We prove a local maximum principle on
superlevel sets where the linearization is uniformly elliptic. A
correction to $|\nabla\log u|^p$ cancels the derivative of $f$.
This allows us to compare inverse radial functions on expanding
balls before a global bound for $u$ is available.

\begin{theorem}[Local estimate]\label{local}
	Let $(M^n,g)$ be a complete connected Riemannian manifold without
	boundary, $n\ge2$. Let $o\in M$, $R>0$, $K\ge0$, and suppose
	$\Ric_g\ge-(n-1)K^2g$ on $B_{2R}(o)$. Let $1<p<\infty$ and
	let $f\in C^2((0,\infty))$ be positive and nondecreasing.
	Suppose that for some $\sigma\ge0$, $A_0\ge1$, $L<\infty$ and
	$0<\beta<p^*-p$, one has
	\begin{align}
		&D=\sup_{0<s\le\sigma} H(s)^{1/p}<\infty,\qquad
		sf'(s)\le L f(s)\quad(s>\sigma),\label{hyp}\\
		&\frac{H(t)}{H(s)}\le A_0(t/s)^\beta
		\qquad(t\ge s>\sigma),\label{ratio}\\
		&sf(s)\le p^* J(s)\qquad(s>\sigma,\ 1<p<n).\label{pohoass}
	\end{align}
	Here $H(s)=f(s)/s^{p-1}$, $J(s)=\int_0^s f(t)\,\dd t$ and $D=0$
	when $\sigma=0$. If $u$ is a positive $C^1$ weak solution of
	$-\Delta_pu=f(u)$ on $B_{2R}(o)$, then
	\begin{equation}\label{localeq}
		\sup_{B_R(o)}\big(|\nabla\log u|+H(u)^{1/p}\big)
		\le C(n,p,A_0,L,\beta)(R^{-1}+K+D).
	\end{equation}
	If $\sigma=0$ and $\Ric\ge0$, there is no positive entire solution.
\end{theorem}

\begin{remark}\label{exampleslocal}
	For $f(s)=s^q$ the estimate holds for $0\le q<p^*-1$,
	including $q<p-1$, where $H$ decreases. For $p=2$ this recovers
	the nonnegative exponents in \cite{Lu}. Under \eqref{Ric} on $M$,
	Sun, Wang and Zhang \cite[Theorem~7.1]{SWZ26} state a logarithmic
	gradient estimate for positive $C^1$ nonlinearities satisfying
	$sf'(s)\le q_0 f(s)$ for some $q_0<p^*-1$ on an interval containing
	the essential range of $u$. In Theorem~\ref{local}, $sH'\le\beta H$ suffices
	with $\sigma=0$, $A_0=1$, since $J(s)\ge sf(s)/(p+\beta)$.
	To see how much more
	\eqref{hyp}--\eqref{pohoass} allow, take
	$H(s)=s^d(1+a s^m/(1+s^m))$, where $d,a,m>0$ and
	$(1+a)(p+d)<p^*$. Then $(p+d)J(s)\ge s^{p+d}$ and
	\eqref{ratio} holds with $A_0=1+a$, $\beta=d$, although
	$H'(1)/H(1)=d+am/(4+2a)$ can be arbitrarily large.
	For $1<p<n$ and $m$ large, $f'(1)/f(1)>p^*-1$, so no such
	$q_0$ works on any interval containing $1$.
	For an example with $H'$ changing sign, take $H=s^d e^{a\sin(\log s)}$,
	$0<d<a<d+p-1$, $e^{2a}(p+d)<p^*$ and $A_0=e^{2a}$.
\end{remark}

When $1<p<n$, the inequality $sf(s)\le p^*J(s)$ says precisely
that $J(s)/s^{p^*}$ is nonincreasing. The next theorem measures
how much this quotient must decrease to give a uniform local bound.

\begin{theorem}[A criterion for local estimates]\label{criterion}
	Let $1<p<n$ and let $f\in C^2((0,\infty))$ be positive and
	nondecreasing. Write $H(s)=f(s)/s^{p-1}$ and $J(s)=\int_0^s f(t)\,\dd t$.
	Suppose that for some $L<\infty$,
	\[
		sf'(s)\le Lf(s),\qquad sf(s)\le p^*J(s)\qquad(s>0).
	\]
	For positive $C^1$ weak solutions of $-\Delta_pu=f(u)$ the following
	statements are equivalent.
	\begin{enumerate}[label=\rmfamily(\roman*)]
		\item On every Euclidean ball $B_{2R}$, each solution satisfies
		$\sup_{B_R}|\nabla\log u|\le C/R$.
		\item On every Euclidean ball $B_{2R}$, each solution satisfies
		$\sup_{B_R}H(u)^{1/p}\le C/R$.
		\item On every complete connected Riemannian $n$-manifold without
		boundary, if $\Ric\ge-(n-1)K^2g$ on $B_{2R}(o)$ with $K\ge0$,
		each solution there satisfies
		\begin{equation}\label{joint}
			\sup_{B_R(o)}\big(|\nabla\log u|+H(u)^{1/p}\big)
			\le C(R^{-1}+K).
		\end{equation}
		\item There exist $\tau>1$ and $0<\theta<1$ such that
		\begin{equation}\label{strictscale}
			J(\tau s)\le\theta\tau^{p^*}J(s)\qquad(s>0).
		\end{equation}
	\end{enumerate}
	The constants in \textup{(i)}--\textup{(iii)} may depend on $n,p,f$
	only. In either \textup{(i)} or \textup{(ii)} it suffices to test
	radial solutions about the center of the ball, for all $R>0$.
\end{theorem}

\begin{remark}
	For $H(s)=s^{p^*-p}/\log(e+s)^a$, $0<a<p^*-p$, we have
	$sf(s)<p^*J(s)$ since $f(s)/s^{p^*-1}$ strictly decreases.
	Yet $J(\tau s)/J(s)\to\tau^{p^*}$ as $s\to\infty$ for every
	$\tau>1$. Thus even the strict pointwise inequality allows
	critical concentration. Proposition~\ref{small} treats the critical
	power and the exponential under an integral smallness condition.
\end{remark}

We now turn to sharp comparison on $M$. In Section~\ref{localproof}
the equality case of the tangential trace estimate and the Ricci bound
lead to $S''=k^2S$, $S(0)=0$, $S'(0)=1$. For $k>0$ let $S_k(t)=\sinh(kt)/k$
and put $S_0(t)=t$. For $b>0$ denote by $U_{k,b}$ the decreasing
solution, up to its first zero, of
\begin{equation}\label{radial}
	\left\{\begin{aligned}
		\big(S_k^{n-1}(-U')^{p-1}\big)'&=S_k^{n-1}f(U),\\
		U(0)&=b,\qquad U'(0)=0 .
	\end{aligned}\right.
\end{equation}

\begin{theorem}[Sharp gradient comparison and rigidity]\label{main}
	Let $(M^n,g)$ be a complete connected Riemannian manifold without
	boundary, $n\ge2$, with $\Ric\ge-(n-1)K^2g$, $K>0$.
	Let $p>1$ and $f\in C^2((0,\infty))$ be positive and nondecreasing.
	Write $H(s)=f(s)/s^{p-1}$ and assume
	\begin{equation}\label{ends}
		H(+\infty)=\infty,\qquad
		0\le \lambda:=H(0+)\le\lambda_K:=\left(\frac{(n-1)K}{p}\right)^p .
	\end{equation}
	If $\lambda=\lambda_K$, assume also that
	$H(s)-\lambda=O(s^\epsilon)$ as $s\downarrow0$ for some $\epsilon>0$.
	For $1<p<n$ suppose that for some $\sigma\ge0$, $A_0\ge1$,
	$L<\infty$ and $0<\beta<p^*-p$ one has
	\begin{gather}
		sf'(s)\le L f(s),\qquad
		\frac{H(t)}{H(s)}\le A_0(t/s)^\beta
		\quad(t\ge s>\sigma),\label{globalgrowth}\\
		sf(s)\le p^*\int_0^s f(t)\,\dd t\quad(s>\sigma).
		\label{globalpoho}
	\end{gather}
	For $p=n$ assume either \eqref{globalgrowth} for some finite
	$\sigma\ge0$, $A_0\ge1$, $L,\beta>0$, or
	$\lim_{s\to\infty}f'(s)/f(s)\in(0,\infty)$. For $p>n$ no further
	growth assumption is needed. Then the number
	\begin{equation}\label{model}
		b_K=\max\{b>0:U_{K,b}(t)>0\text{ for all }t\ge0\}
	\end{equation}
	exists and is finite. The profile $U=U_{K,b_K}$ decreases to zero.
	Put
	\begin{equation}\label{speedF}
		F(s)=-U'\big(U^{-1}(s)\big),\qquad 0<s\le b_K.
	\end{equation}
	If $u$ is a positive $C^1$ weak solution of $-\Delta_pu=f(u)$ on
	$M$, then
	\begin{equation}\label{sharp}
		u(x)\le b_K,\qquad |\nabla u(x)|\le F(u(x)),\qquad x\in M .
	\end{equation}
	Moreover, $U^{-1}(u)$ is $1$-Lipschitz on $M$.
	If equality holds in either inequality in \eqref{sharp} at one
	point, including a critical point, then, up to an isometry,
	\begin{equation}\label{rigid}
		(M,g)=\mathbb H^n_{-K^2},\qquad u(x)=U(d_g(o,x))
	\end{equation}
	for some $o\in M$. Conversely, \eqref{rigid} realizes the
	height bound at $o$ and the gradient bound at every point.
\end{theorem}

\begin{remark}\label{examples}
	Since $U'<0$ on $(0,\infty)$, $F$ is positive on $(0,b_K)$ and
	$F(b_K)=0$. The following examples illustrate the hypotheses.
	\begin{enumerate}[label=\rmfamily(\roman*)]
		\item For $0\le\lambda\le\lambda_K$, $a_i>0$, $0<d_i\le\beta<p^*-p$,
		take
		\begin{equation}\label{mixture}
			f(s)=s^{p-1}\left(\lambda+\sum_{i=1}^l a_i s^{d_i}\right)
			\quad\text{or}\quad f(s)=s^{p-1}\big(\lambda+\log(1+s^\beta)\big).
		\end{equation}
		Both satisfy $0\le sH'\le\beta H$. The finite sum can be replaced
		by $\int s^d\,\dd\mu(d)$ for any nonzero finite positive measure
		on $(0,\beta]$ supported away from zero, as in the case $p=2$,
		$\lambda=0$ of \cite[Proposition~2.9]{Sun}.
		For the second, $J(s)\sim(\beta/2)s^2\log s$ when $p=2$, so that
		the tail integral in \cite[Section~2]{Sun} diverges.
		\item For $1<p<n$ and $0<d<p^*-p$ take
		$f(s)=s^{p^*-1}/(1+s^{p^*-p-d})$. Then $H$ increases,
		$f(s)/s^{p^*-1}$ decreases, and $s^d/2\le H(s)\le s^d$ for
		$s\ge1$. One can also set $f=s^{p^*-1}$ on $(0,1]$ and
		interpolate $sH'/H$ smoothly from $p^*-p$ to $d$ on $[1,2]$,
		keeping it equal to $d$ thereafter. For this latter source
		every Euclidean bubble of height at most one is a solution.
		Thus the term $D$ in \eqref{localeq} cannot be dropped.
		\item For $p\ge n$ the theorem includes
		$f(s)=s^{p-1}(\lambda+e^{as}-1)$ for every $a>0$.
		For $p>n$ one may replace $as$ by $as^d$ for any $d>0$.
		For $1<p<n$ one may take $H(s)=s^d e^{as/(1+s)}$,
		$0<d<p^*-p$, with arbitrary $a>0$, since
		$sf/J\to p+d$ at infinity. For genuine exponential growth when
		$p<n$, see Corollary~\ref{boundedbranch}.
	\end{enumerate}
\end{remark}

Integrating the radial equation gives a bound in terms of the
potential drop. Its coefficient reflects the volume growth at the
center of the radial solution.

\begin{corollary}[An integral gradient bound]\label{integralgrad}
	Let $M,p,K,f$ and $u$ satisfy Theorem~\ref{main}. Then
	\begin{equation}\label{gradientprimitive}
		|\nabla u(x)|^p\le\frac{p}{n(p-1)}
		\int_{u(x)}^{b_K} f(s)\,\dd s,\qquad x\in M .
	\end{equation}
	The coefficient is optimal for each fixed $f$ and $K$.
	The inequality is strict where $u<b_K$. Equality at a point
	$o$ holds precisely for the solution in \eqref{rigid} centered at $o$.
\end{corollary}

For $f(s)=s^{p-1+d}$, $0<d<p^*-p$, the right hand side of
\eqref{gradientprimitive} is $p(b_K^{p+d}-u^{p+d})/[n(p-1)(p+d)]$.
The ratio of $|\nabla u|^p$ to this bound tends to one as $r\downarrow0$
on the model. For the logarithmic gradient the maximizing radius
depends on the exponent.

\begin{theorem}[Sharp logarithmic gradient estimate]\label{power}
	Let $(M^n,g)$ be complete, connected and without boundary, $n\ge2$,
	with $\Ric_g\ge-(n-1)K^2g$, $K>0$. Let $p>1$, $0<d<p^*-p$ and
	$f(s)=s^{p-1+d}$. Suppose $u$ is a positive $C^1$ weak solution of
	$-\Delta_pu=u^{p-1+d}$ on $M$. Let $U=U_{K,b_K}$ be the radial
	solution of \eqref{radial} with the largest admissible central value
	\eqref{model}. Set
	\[
		z(r)=-\frac{U'(r)}{U(r)},\qquad
		L=\frac{(n-1)K}{p-1},\qquad d_c=\frac{2(p-1)}{n-1}.
	\]
	Then $z(r)\to L$ as $r\to\infty$ and the following assertions hold.
	\begin{enumerate}[label=\rmfamily(\roman*)]
		\item If $0<d\le d_c$, then $z'(r)>0$ for all $r>0$ and
		$|\nabla\log u|<L$ everywhere. The constant $L$ is optimal.
		\item If $d_c<d<p^*-p$, there is a unique $r_d>0$ such that
		$z'(r_d)=0$. We have $z''(r_d)<0$, $z'>0$ on $(0,r_d)$ and
		$z'<0$ on $(r_d,\infty)$. The sharp inequality is
		\begin{equation}\label{peak}
			|\nabla\log u|\le C_d=z(r_d)>L .
		\end{equation}
		Equality holds at $x$ if and only if \eqref{rigid} holds
		and $d_g(o,x)=r_d$.
		\item For $d>d_c$ sufficiently close to $d_c$ and fixed $n,p,K$,
		there are constants $c,C>0$ independent of $d$ such that
		\begin{equation}\label{peaklimit}
			\frac{c}{d-d_c}\le r_d\le\frac{C}{d-d_c},\qquad
			\lim_{d\downarrow d_c}\frac{(C_d-L)e^{2Kr_d}}{d-d_c}
			=\frac{2L}{d_c(1+d_c)} .
		\end{equation}
	\end{enumerate}
\end{theorem}

\begin{remark}
	In 2024, He, Sun and Wang \cite[Theorem~2.5]{HSW} obtained
	the bound $L$ for $0<d\le d_c$. In 2025, He, Ma and Wang
	\cite[Theorem~1.4]{HMW} obtained the same bound in this range.
	Part \textup{(i)} establishes optimality and excludes pointwise
	equality. For $d_c<d<2d_c$, put $\delta_0=d/d_c-1$. Substituting
	$q=p-1+d$, $\kappa=K^2$ and $b=1,c=0$ in \cite{HMW}, and using
	$\delta_0$ in \cite{HSW}, we obtain the comparison
	\begin{equation}\label{improved}
		L<C_d<
		\underbrace{\frac{L}{(1-\delta_0^2)^{1/2}}}_{\text{He--Ma--Wang}}
		<\underbrace{\frac{L}{(1-\delta_0)^{1/2}}}_{\text{He--Sun--Wang}} .
	\end{equation}
	The strict improvement follows from nondegeneracy at $r_d$. The maximizing
	sphere recedes to infinity as $d\downarrow d_c$, and $C_d-L$
	decays faster than any power of $d-d_c$. For $p=2$ the exponent
	in \eqref{introexample} is precisely $1+d_c$.
\end{remark}

For $\Ric\ge0$ the upper endpoint in the following result is the
supremum of the given solution. Neither attainment of this supremum
nor a power law for $f$ is assumed.

\begin{theorem}[Rigidity at critical growth]\label{critical}
	Let $(M^n,g)$ be a complete connected Riemannian manifold without
	boundary with $\Ric_g\ge0$, $1<p<n$. Let $f\in C^2((0,\infty))$
	be positive and nondecreasing, and let $u$ be a bounded positive
	$C^1$ weak solution of $-\Delta_pu=f(u)$ on $M$. Put $a=\sup_M u$.
	If
	\[
		sf(s)\le p^*\int_0^s f(t)\,\dd t\qquad(0<s\le a),
	\]
	then $f(s)=cs^{p^*-1}$ on $(0,a]$ for some $c>0$. Moreover,
	$(M,g)$ is isometric to $\mathbb R^n$ and for some $x_0\in\mathbb R^n$,
	\[
		u(x)=a(1+d|x-x_0|^{p/(p-1)})^{-(n-p)/p},\quad
		d=\frac{p-1}{n-p}\left(\frac cn\right)^{1/(p-1)}
		a^{(p^*-p)/(p-1)} .
	\]
	In particular,
	\begin{equation}\label{criticalF}
		|\nabla u|^p=\frac{c(n-p)}{n(p-1)}u^{p^*}
		\left[\left(\frac au\right)^{p/(n-p)}-1\right].
	\end{equation}
\end{theorem}

\begin{remark}
	The first step is to prove that $J(s)/s^{p^*}$ is constant on
	$(0,a]$. The classification of He, Sun and Wang \cite{HSWcrit}
	then applies. For the pure critical power their theorem requires
	no boundedness assumption. To distinguish the integral hypothesis
	from the monotonicity in \cite{Zhang}, set $m=p^*$ and
	$J(s)=s^m(1+\epsilon e^{-s})$. For $\epsilon>0$ sufficiently small,
	$f=J'$ is positive and increasing, and
	\[
		mJ-sf=\epsilon s^{m+1}e^{-s}>0,\qquad
		(f/s^{m-1})'=\epsilon(s-m-1)e^{-s}.
	\]
	Hence there is no bounded positive entire solution under $\Ric\ge0$,
	although the normalized source changes monotonicity.
\end{remark}

Our second problem concerns the geometry of the level sets under a
conformal change of metric. For $n\ge3$ and $p=2$, the change
$\bar g=\eta^{4/(n-2)}g$, $\eta>0$, gives the scalar curvature equation
\[
	-\frac{4(n-1)}{n-2}\Delta_g\eta+R_g\eta
	=R_{\bar g}\eta^{(n+2)/(n-2)} .
\]
In 2025, Liu, Ma, Qing and Zhong \cite[Section~2]{LMQZ} related the
$p$-Laplace equation to the intermediate Schouten curvature
\begin{equation}\label{Ap}
	A_g^{(p)}=\frac{1}{n-2}
	\left((p-2)\Ric_g+\frac{n-p}{2(n-1)}R_g\,g\right),
\end{equation}
In particular $A_g^{(2)}=R_g g/(2(n-1))$ and $A_g^{(n)}=\Ric_g$.
We use \eqref{Ap} also for $p>n$. For $1<p<n$, put
$\bar g=\eta^{4(p-1)/(n-p)}g$, $e=\nabla\eta/|\nabla\eta|$ and
$\bar e=\eta^{-2(p-1)/(n-p)}e$. At a regular point their transformation
formula reads
\[
	\eta^{4(p-1)/(n-p)}A_{\bar g}^{(p)}(\bar e,\bar e)
	-A_g^{(p)}(e,e)
	=-\frac{2(p-1)}{n-p}\frac{\Delta_p\eta}{\eta|\nabla\eta|^{p-2}} .
\]
In 2026, Sun \cite[Theorem~1.3]{Sun} used the equation
$-\Delta_h\rho=q(\rho)$ for a defining function of a compactification
$h=\rho^2g$ to bound the boundary scalar curvature by that of the
corresponding hyperbolic model. For gradient estimates for conformal
$p$-Green functions under a positive Ricci lower bound see Wang
\cite{WG}.

We ask how the gradient deficit $F(u)^p-|\nabla u|^p$ determines
the change in curvature at an interior point.
For the profile in Theorem~\ref{main}, write
\begin{equation}\label{notation}
	\Omega=\{u<b_K\},\quad \mathcal N=\{|\nabla u|>0\},\quad
	v=U^{-1}(u),\quad w=|\nabla v|^2=\frac{|\nabla u|^2}{F(u)^2}
	\quad\text{on }\Omega .
\end{equation}
The key point is that $v$ is a distance function on the equality
model. For a function $\rho$ of $v$, the normal part of the conformal
change splits into a radial term and a multiple of $1-w^{p/2}$.
The radial $p$-Green function
\[
	G(t)=\int_t^\infty S_K(r)^{-(n-1)/(p-1)}\,\dd r
\]
allows us to cancel the radial term. We compare unit normals
$\nu=\nabla v/|\nabla v|$ and $\widetilde\nu=\rho(v)^{-1}\nu$
on $\mathcal N$. We set $c_p=(n+p-2)/2$, so $A_g^{(p)}=c_p\kappa g$
in constant sectional curvature $\kappa$.

\begin{theorem}[Complete conformal metrics]\label{green}
	Fix $n\ge3$, $K>0$, $p>1$. Consider complete connected $n$-manifolds
	without boundary with $\Ric_g\ge-(n-1)K^2g$. Let
	$f\in C^2((0,\infty))$ be positive and nondecreasing. Assume
	$H=f/s^{p-1}$ tends to infinity at infinity and has limit
	$\lambda\le\lambda_K=((n-1)K/p)^p$ at zero, with
	$H(s)-\lambda=O(s^\epsilon)$ for some $\epsilon>0$ if $\lambda=\lambda_K$.
	For $p\le n$, suppose that for some $\sigma\ge0$, $A_0\ge1$,
	$L<\infty$ and $0<\beta<p^*-p$,
	\[
		sf'(s)\le L f(s),\qquad \frac{H(t)}{H(s)}
		\le A_0(t/s)^\beta\qquad(t\ge s>\sigma).
	\]
	For $p<n$ require also $sf(s)\le p^*J(s)$ for $s>\sigma$.
	For $p=n$ the displayed growth bounds may be replaced by
	$f'(s)/f(s)\to\alpha\in(0,\infty)$ at infinity.
	Let $v=U^{-1}(u)$ as in \eqref{notation}. For each positive
	$\rho\in C^2((0,\infty))$, the following are equivalent.
	\begin{enumerate}[label=\rmfamily(\roman*)]
		\item For every such manifold and every positive $C^1$ weak
		solution of $-\Delta_pu=f(u)$, the length metric induced by
		$\widetilde g=\rho(v)^2g$ on $\Omega=\{u<b_K\}$ is complete
		and at every regular point
		\begin{equation}\label{normalorder}
			\rho(v)^2 A_{\widetilde g}^{(p)}(\widetilde\nu,\widetilde\nu)
			\ge A_g^{(p)}(\nu,\nu).
		\end{equation}
		\item Both assertions hold for the single solution \eqref{rigid}.
		\item With $\omega=\log\rho$, one has
		\begin{equation}\label{ricomega}
			\int_0^1\rho\,\dd t=\int_1^\infty\rho\,\dd t=\infty,\qquad
			(p-1)\omega''+(n-1)K\coth(Kt)\omega'
			+\frac{n-p}2(\omega')^2\le0 .
		\end{equation}
	\end{enumerate}
	Under these conditions $\omega'<0$ and, with $w=|\nabla v|^2$,
	\begin{align}\label{defect}
		\rho(v)^2 A_{\widetilde g}^{(p)}(\widetilde\nu,\widetilde\nu)
		-A_g^{(p)}(\nu,\nu)
		&\ge-\omega'(v)\frac{f(u)}{F(u)^{p-1}}\,
		w^{1-p/2}(1-w^{p/2})\ge0 .
	\end{align}
	For $(3n-4)/(2n-3)\le p\le n$ we also have
	\begin{equation}\label{absolute}
		A_{\widetilde g}^{(p)}(\widetilde\nu,\widetilde\nu)
		\ge -c_p K^2\rho(v)^{-2}.
	\end{equation}
	Equality at one regular point in \eqref{normalorder} or
	\eqref{absolute} forces \eqref{rigid}. Among factors satisfying
	\eqref{ricomega}, equality in \eqref{normalorder} everywhere on
	the model holds exactly for
	\begin{equation}\label{factor}
		\rho(t)=\begin{cases}
			(a+bG(t))^{2(p-1)/(n-p)},&1<p<n,\quad a,b>0,\\
			a\exp(bG(t)),&p=n,\quad a>0,\ b\ge1,\\
			a(1-G(t)/G(0))^{2(p-1)/(n-p)},&p>n,\quad a>0.
		\end{cases}
	\end{equation}
\end{theorem}

\begin{remark}
	For $1<p<n$ put $\eta=1+G(v)$. Proposition~\ref{weakgreen} gives
	\[
		-\Delta_p\eta=\frac{f(u)}{S_K(v)^{n-1}F(u)^{p-1}}
		\left(1-\frac{|\nabla u|^p}{F(u)^p}\right)\ge0
	\]
	weakly on $\Omega$, including the critical points of $u$.
\end{remark}

For $H(s)=s^d$ or $H(s)=\log(1+s^d)$, $0<d<p^*-p$, the function
$sH'(s)/H(s)$ is positive and nonincreasing. Under this condition
the radial family on $\mathbb H^n_{-K^2}$ realizes every gradient
length in $[0,F(s)]$ at height $s$ (Lemma~\ref{allslopes}).
This determines the optimal normal curvature bound at each height.

\begin{theorem}[Comparison with space forms]\label{round}
	Let $(M^n,g)$ be complete, connected and without boundary, $n\ge3$,
	with $\Ric_g\ge-(n-1)K^2g$, $K>0$. Let $1<p\le n$ and let
	$f\in C^2((0,\infty))$ be positive and nondecreasing. Assume
	$H=f/s^{p-1}$ tends to infinity at infinity and has limit
	$\lambda\le\lambda_K=((n-1)K/p)^p$ at zero, with
	$H(s)-\lambda=O(s^\epsilon)$ for some $\epsilon>0$ if $\lambda=\lambda_K$.
	Suppose that for some $\sigma\ge0$, $A_0\ge1$,
	$L<\infty$ and $0<\beta<p^*-p$,
	\[
		sf'(s)\le L f(s),\qquad \frac{H(t)}{H(s)}
		\le A_0(t/s)^\beta\qquad(t\ge s>\sigma).
	\]
	For $p<n$ require also $sf(s)\le p^*J(s)$ for $s>\sigma$.
	For $p=n$ the displayed growth bounds may be replaced by
	$f'(s)/f(s)\to\alpha\in(0,\infty)$ at infinity.
	Let $u$ be a positive $C^1$ weak solution of $-\Delta_pu=f(u)$
	on $M$ and $U=U_{K,b_K}$ the profile of \eqref{model}.
	Put $v=U^{-1}(u)$ and $\widetilde g=\rho(v)^2g$. At regular points
	of $u$ the following comparisons hold.
	\begin{enumerate}[label=\rmfamily(\roman*)]
		\item For $2<p\le n$ let $\rho(t)=\sech(Kt)$. At a regular
		point put $t=v$ and set
		\[
			a=K\tanh(Kt)\frac{f(U(t))}{|U'(t)|^{p-1}},\qquad
			b=c_pK^2(1+\rho(t)^2).
		\]
		Then
		\begin{equation}\label{envelope}
			A_{\widetilde g}^{(p)}(\widetilde\nu,\widetilde\nu)
			\ge c_pK^2+\rho(t)^{-2}
			\min_{0<y\le1}\{a(y^{1-p/2}-y)-b(1-y)\}.
		\end{equation}
		In particular,
		\begin{equation}\label{sphere}
			pa\ge2b\quad\Longrightarrow\quad
			A_{\widetilde g}^{(p)}(\widetilde\nu,\widetilde\nu)\ge c_pK^2.
		\end{equation}
		The condition holds for all sufficiently small $t>0$.
		If $sH'(s)/H(s)$ is positive and nonincreasing on $(0,\infty)$,
		\eqref{envelope} is optimal
		at every height. In this case the bound $c_pK^2$ holds for all
		solutions at the specified height if and only if $pa\ge2b$.
		\item For $1<p\le2$ and $T>0$ set
		\[
			\rho(t)=\frac{\sinh(KT)}{\cosh(KT)-\cosh(Kt)},\qquad 0\le t<T .
		\]
		On $\{u>U(T)\}$ the induced length metric is complete on
		each component and
		\begin{equation}\label{hypball}
			\rho(v)^2\left(A_{\widetilde g}^{(p)}
			(\widetilde\nu,\widetilde\nu)+c_pK^2\right)
			\ge A_g^{(p)}(\nu,\nu)+c_pK^2.
		\end{equation}
		In particular $A_{\widetilde g}^{(p)}(\widetilde\nu,\widetilde\nu)
		\ge-c_pK^2$ if $(3n-4)/(2n-3)\le p\le2$.
		If $sH'(s)/H(s)$ is positive and nonincreasing and $2<p\le n$,
		the normal curvature
		for this factor has no finite lower bound at any fixed $0<t<T$,
		even on $\mathbb H^n_{-K^2}$.
	\end{enumerate}
	Equality at one regular point in \eqref{sphere} under $pa\ge2b$,
	or in \eqref{hypball} for $1<p\le2$, is equivalent to \eqref{rigid}.
	In that case the respective metrics are an open round hemisphere
	of curvature $K^2$ and, on $\{v<T\}$, $\mathbb H^n_{-K^2}$.
\end{theorem}

\begin{remark}
	When $p=2$, \eqref{hypball} reduces to
	$\rho(v)^2(R_{\widetilde g}+n(n-1)K^2)\ge R_g+n(n-1)K^2$.
	For $p=n$, \eqref{sphere} gives
	$\Ric_{\widetilde g}(\widetilde\nu,\widetilde\nu)\ge(n-1)K^2$
	near the largest height.
\end{remark}
The radial equation also indicates what changes for
$-\Delta_pu=f(u)|\nabla u|^q$ (see \cite{BV,LZ,SWZ}). For $0<q<p-1$,
$y=-U'>0$ and $\gamma=(p-1-q)/(p-1)$ one obtains
\[
	(y^{p-1-q})'+\gamma(n-1)(S_k'/S_k)y^{p-1-q}=\gamma f(U).
\]
The behavior at $y=0$ requires separate analysis since constants
solve this equation. For the weighted $p$-Laplacian on
$(M,g,e^{-\phi}\dd V)$, see \cite{DD,HL}. Equality in the weighted
trace inequality with effective dimension $m>n$ would give
$\partial_r\phi=-(m-n)S_k'/S_k$ for $v=r$ on the radial model,
which is singular at the pole.

\section{The \texorpdfstring{$p$}{p}-Bochner formula and a local maximum principle}\label{prelim}

\subsection{Differential identities}
In the differential formulas $v$ denotes a smooth function of $u$ with nonvanishing
derivative in the range under consideration. All differentiations
are on $\mathcal N$. On relatively compact subsets of this set the
equation is uniformly elliptic. Interior regularity and differentiation
of the equation give the required $C^3$ regularity
(see \cite[Chapters~6 and~15]{GT}). Put
\begin{equation}\label{linear}
	w=|\nabla v|^2,\qquad A=I+(p-2)\frac{\nabla v\otimes\nabla v}{w},
	\qquad \mathcal L_p\psi=\Div(w^{\frac p2-1}A\nabla\psi).
\end{equation}
Indeed, differentiating the flux gives
\[
	\left.\frac{\dd}{\dd s}\right|_{s=0}
	|\nabla(v+s\psi)|^{p-2}\nabla(v+s\psi)
	=w^{\frac p2-1}\left(\nabla\psi+(p-2)
	\frac{\ip{\nabla v,\nabla\psi}}{w}\nabla v\right).
\]
The eigenvalues of $A$ are $p-1,1,\ldots,1$. In particular the
ellipticity ratio of $A$ is independent of $w$.

\begin{lemma}\label{bochner}
	For $w>0$ one has
	\begin{align}
		\frac12\mathcal L_p w
		&=w^{\frac p2-1}\big(|\nabla\nabla v|^2+
		\Ric(\nabla v,\nabla v)\big)
		+\frac{p-2}{4}w^{\frac p2-2}|\nabla w|^2
		+\ip{\nabla v,\nabla\Delta_pv},\label{boch1}\\
		\frac1p\mathcal L_p(w^{p/2})
		&=w^{p-2}\big(|\nabla\nabla v|_A^2+
		\Ric(\nabla v,\nabla v)\big)
		+w^{\frac p2-1}\ip{\nabla v,\nabla\Delta_pv},\label{boch2}
	\end{align}
	where $|\nabla\nabla v|_A^2=A^{ik}A^{jl}v_{ij}v_{kl}$.
	Choose an orthonormal frame with $e_1=w^{-1/2}\nabla v$.
	For $\ell>0$,
	\begin{align}\label{boch3}
		\frac{\mathcal L_p(w^\ell)}{2\ell w^{\ell+p/2-2}}
		&=(p-1)(2\ell-1)v_{11}^2
		+(2\ell+p-2)\sum_{i=2}^n v_{1i}^2+\sum_{i,j=2}^n v_{ij}^2\notag\\
		&\quad+\Ric(\nabla v,\nabla v)
		+w^{1-\frac p2}\ip{\nabla v,\nabla\Delta_pv}.
	\end{align}
\end{lemma}

\begin{proof}
	We give the computation following the linearization in
	\cite{KN,WC,WH}. Take a normal orthonormal frame at the point and
	sum over repeated indices. Since $w_i=2v_jv_{ji}$, we have
	\begin{align*}
		\nabla_j(w^{\frac p2-1}v_i)
		&=w^{\frac p2-1}v_{ij}+(p-2)w^{\frac p2-2}v_iv_kv_{kj}
		=w^{\frac p2-1}A^{ik}v_{kj},\\
		\frac12w^{\frac p2-1}A^{ik}w_k
		&=v_j\nabla_j(w^{\frac p2-1}v_i).
	\end{align*}
	Commuting derivatives of the one-form $w^{p/2-1}\dd v$, we get
	\begin{align*}
		\frac12\mathcal L_pw
		&=v_{ij}\nabla_j(w^{\frac p2-1}v_i)
		+v_j\nabla_i\nabla_j(w^{\frac p2-1}v_i)\\
		&=w^{\frac p2-1}\sum_{i,j}v_{ij}^2
		+(p-2)w^{\frac p2-2}\sum_j\left(\sum_i v_i v_{ij}\right)^2\\
		&\quad+v_j\nabla_j\nabla_i(w^{\frac p2-1}v_i)
		+w^{\frac p2-1}R_{jk}v_jv_k .
	\end{align*}
	This gives \eqref{boch1}. Next,
	\begin{align*}
		\frac1p\mathcal L_p(w^{p/2})
		&=\frac12w^{\frac p2-1}\mathcal L_pw
		+\frac{p-2}{4}w^{p-3}\ip{A\nabla w,\nabla w},\\
		\ip{A\nabla w,\nabla w}
		&=|\nabla w|^2+(p-2)w^{-1}\ip{\nabla v,\nabla w}^2,\\
		A^{ik}A^{jl}v_{ij}v_{kl}
		&=|\nabla\nabla v|^2+\frac{p-2}{2w}|\nabla w|^2
		+\frac{(p-2)^2}{4w^2}\ip{\nabla v,\nabla w}^2 .
	\end{align*}
	Substituting these identities proves \eqref{boch2}. Finally,
	\begin{align*}
		\mathcal L_p(w^\ell)&=\ell w^{\ell-1}\mathcal L_pw+
		\ell(\ell-1)w^{\ell+p/2-3}\ip{A\nabla w,\nabla w},\\
		\frac{\mathcal L_p(w^\ell)}{2\ell w^{\ell+p/2-2}}
		&=\frac12w^{1-p/2}\mathcal L_pw+
		\frac{\ell-1}{2w}\ip{A\nabla w,\nabla w},\\
		\frac{|\nabla w|^2}{4w}&=v_{11}^2+\sum_{i=2}^n v_{1i}^2,\qquad
		\frac{\ip{A\nabla w,\nabla w}}{4w}
		=(p-1)v_{11}^2+\sum_{i=2}^n v_{1i}^2 .
	\end{align*}
	The coefficients of $v_{11}^2$ and $v_{1i}^2$, $i>1$, are
	$(p-1)+2(\ell-1)(p-1)$ and $p+2(\ell-1)$, respectively.
	This proves \eqref{boch3}.
\end{proof}

\subsection{A weak maximum principle on a ball}
A local maximum argument for $\mathcal L_p$ with a radial cutoff
involves $\nabla^2r(e_1,e_1)$ as well as $\Delta r$. We use a
Dirichlet comparison to avoid this directional second derivative.

\begin{lemma}\label{drop}
	Let $D=B_r(x)$, $Kr\le1$, and assume \eqref{Ric} on $B_{10r}(x)$.
	Suppose $T$ is measurable and symmetric, with $aI\le T\le bI$,
	$0<a\le b$. If $W\ge0$ is continuous, bounded and in $H^1(D)$,
	and satisfies
	\[
		\Div(T\nabla W)\ge r^{-2}W\quad\text{weakly on }D,
	\]
	then $W(x)\le(1-\theta)\sup_D W$ for some
	$\theta=\theta(n,a,b)>0$.
\end{lemma}

\begin{proof}
	Write $\dd\mu=\dd V/|D|$ and
	\[
		\mathcal B(\varphi,\psi)=\int_D
		\big(\varphi\psi+r^2\ip{T\nabla\varphi,\nabla\psi}\big)\,\dd\mu .
	\]
	Let $0\le h\in C_c^\infty(B_{r/2}(x))$ satisfy
	$\int_D h\,\dd\mu=1$. By coercivity there is a unique
	$P\in H_0^1(D)$ such that
	\[
		\mathcal B(P,\psi)=\int_Dh\psi\,\dd\mu,\qquad \psi\in H_0^1(D).
	\]
	Testing with the negative part gives $P\ge0$. For every bounded
	$V\ge0$ in $H^1(D)$ we claim
	\begin{equation}\label{dual}
		\mathcal B(P,V)\le\int_DhV\,\dd\mu .
	\end{equation}
	Indeed $VP/(P+\epsilon)$ is an admissible test function by
	truncation and approximation in $H_0^1(D)$. We have
	\begin{align*}
		\int_D hV\,\dd\mu
		&\ge\mathcal B\left(P,V\frac{P}{P+\epsilon}\right)\\
		&=\int_D\frac{P}{P+\epsilon}
		\big(PV+r^2\ip{T\nabla P,\nabla V}\big)\,\dd\mu\\
		&\quad+r^2\int_D\frac{\epsilon V}{(P+\epsilon)^2}
		\ip{T\nabla P,\nabla P}\,\dd\mu .
	\end{align*}
	Discard the last integral and let $\epsilon\downarrow0$, using
	$\nabla P=0$ a.e. on $\{P=0\}$. In particular $V=1$ gives
	$0<d=\int_D P\,\dd\mu\le1$.
	The local Sobolev inequality \cite[Theorem~3.1]{SC} gives,
	for some $\chi>1$ depending only on $n$,
	\[
		\left(\int_D|\psi|^{2\chi}\,\dd\mu\right)^{1/\chi}
		\le C(n,a)\mathcal B(\psi,\psi),\qquad \psi\in H_0^1(D).
	\]
	With $P_k=\min(P,k)$ we find
	\[
		k^2\mu\{P\ge k\}^{1/\chi}\le C\mathcal B(P_k,P_k)
		\le C\mathcal B(P,P_k)\le Ck .
	\]
	Choose $0<2\eta<\min\{1,\chi-1\}$. Integration in $k$ yields
	\[
		\int_D P^{1+2\eta}\,\dd\mu
		\le 1+C(1+2\eta)\int_1^\infty k^{2\eta-\chi}\,\dd k\le C.
	\]
	Testing next with
	$d^{-\eta}-(P+d)^{-\eta}$ gives
	\[
		a\eta r^2\int_D(P+d)^{-1-\eta}|\nabla P|^2\,\dd\mu
		\le d^{-\eta}.
	\]
	By the Cauchy--Schwarz inequality,
	\begin{align*}
		\int_D(P+d)^{1+\eta}\,\dd\mu
		&\le (2d)^{1/2}\left(\int_D(P+d)^{1+2\eta}\,\dd\mu\right)^{1/2}
		\le C d^{1/2},\\
		r\int_D|\nabla P|\,\dd\mu
		&\le C d^{-\eta/2}
		\left(\int_D(P+d)^{1+\eta}\,\dd\mu\right)^{1/2}
		\le C d^{1/4-\eta/2}.
	\end{align*}
	Take a Lipschitz cutoff $\xi$ supported in $D$, equal to one on
	$B_{r/2}(x)$, with $0\le\xi\le1$ and $|\nabla\xi|\le4/r$.
	Then $1=\mathcal B(P,\xi)\le d+C d^{1/4-\eta/2}$. Thus
	$d\ge\theta>0$ independently of $h$. Put $m=\sup_D W$.
	The weak inequality for $W$ gives $\mathcal B(P,W)\le0$.
	Take $V=m-W$ in \eqref{dual}. Then
	\[
		m\theta\le m d\le \mathcal B(P,m-W)
		\le m-\int_D hW\,\dd\mu.
	\]
	Let the supports of $h$ shrink to $x$ and use continuity of $W$.
\end{proof}

\subsection{Cancellation in the logarithmic estimate}
\begin{lemma}\label{diffineq}
	Let $u>0$ solve $-\Delta_pu=f(u)$ on a ball. In this lemma and
	Proposition~\ref{conditional}, $f$ may have either sign and need
	only be $C^2$ on an open interval containing the range. Set
	$v=-\log u$, $w=|\nabla v|^2$, $h(v)=H(e^{-v})$. For any fixed
	$v_0$ in the range put
	\begin{equation}\label{correct}
		Z=\frac{w^{p/2}}p-\frac1{p-1}\int_{v_0}^v h(t)\,\dd t .
	\end{equation}
	Then on $\{w>0\}$,
	\begin{align}\label{diffineq2}
		\mathcal L_p Z
		&=w^{p-2}\big(|\nabla\nabla v|_A^2+\Ric(\nabla v,\nabla v)\big)
		+p(p-1)w^{p/2-1}\ip{\nabla v,\nabla Z}\notag\\
		&\quad+h w^{p/2}-h^2.
	\end{align}
\end{lemma}

\begin{proof}
	Since $\nabla u=-u\nabla v$, we have
	\begin{align}
		-f(u)&=-\Div(u^{p-1}w^{p/2-1}\nabla v)
		=u^{p-1}\big(-\Delta_p v+(p-1)w^{p/2}\big),\notag\\
		\Delta_p v&=(p-1)w^{p/2}+h(v),\label{logp}\\
		\nabla\Delta_p v&=(p-1)\nabla w^{p/2}+h'\nabla v
		=p(p-1)\nabla Z+(p h+h')\nabla v.\notag
	\end{align}
	For any $C^2$ function $\psi$ of one variable,
	\[
		\mathcal L_p(\psi(v))=(p-1)\big(\psi''(v)w^{p/2}
		+\psi'(v)\Delta_pv\big)
	\]
	since $A\nabla v=(p-1)\nabla v$. For $\psi=Z-w^{p/2}/p$ this gives
	\[
		\mathcal L_p(\psi(v))=-h'w^{p/2}-(p-1)h w^{p/2}-h^2 .
	\]
	Adding \eqref{boch2} cancels $h'w^{p/2}$ and gives \eqref{diffineq2}.
	In the frame of Lemma~\ref{bochner},
	\begin{align}\label{traceZ}
		w^{p-2}|\nabla\nabla v|_A^2
		&\ge\frac{w^{p-2}}n\left((p-1)v_{11}+\sum_{i>1}v_{ii}\right)^2
		=\frac1n\big((p-1)w^{p/2}+h\big)^2 .
	\end{align}
\end{proof}

\begin{proposition}\label{conditional}
	Suppose \eqref{Ric} holds on $B_{2R}(o)$.
	If $|H(u)|\le D^p$ there, then
	\begin{equation}\label{conditionaleq}
		\sup_{B_R(o)}|\nabla\log u|\le C(n,p)(R^{-1}+K+D).
	\end{equation}
	If instead $|f(u)|\le B$ there, then on $B_R(o)$
	\begin{equation}\label{shifted}
		|\nabla u|\le C(n,p)\big((R^{-1}+K)u+B^{1/p}u^{1/p}\big).
	\end{equation}
\end{proposition}

\begin{proof}
	If \eqref{conditionaleq} fails, choose a sequence of solutions and
	$y\in B_R(o)$ such that, suppressing the indices,
	\[
		\frac{|\nabla v(y)|}{R^{-1}+K+D}\longrightarrow\infty .
	\]
	Put $r=\min\{R/2,1/K\}$ (we use $1/0=+\infty$) and maximize
	$(r-d_g(y,\cdot))|\nabla v|$ on $\overline B_r(y)$ at $x$.
	With $l=r-d_g(x,y)$ and $\mu=|\nabla v(x)|$ we have
	$l\mu\ge r|\nabla v(y)|\to\infty$ and $(K+D)/\mu\to0$.
	In the metric $\mu^2g$ the source is $\mu^{-p}f$, the curvature
	parameter is $K/\mu$, and on the new ball $B_1(x)$,
	\[
		w(x)=1,\qquad w^{1/2}\le(1-1/(l\mu))^{-1},\qquad
		|v-v(x)|\le2,\qquad |h|\le(D/\mu)^p=o(1).
	\]
	Use $v_0=v(x)$ in \eqref{correct}. Every intermediate value of $v$
	occurs in the ball. Hence
	\[
		Z(x)=1/p,\qquad Z=w^{p/2}/p+o(1)\le1/p+o(1)
	\]
	uniformly. On $\{Z>1/(2p)\}$ we have $c\le w\le C$, so
	\eqref{diffineq2} and \eqref{traceZ} give
	\begin{equation}\label{large}
		\mathcal L_p Z\ge c-C|\nabla Z|,\qquad
		a I\le w^{p/2-1}A\le b I
	\end{equation}
	with positive constants depending only on $n,p$. For $\alpha$ large,
	\begin{align*}
		\mathcal L_p(e^{\alpha Z})
		&=\alpha e^{\alpha Z}\big(\mathcal L_p Z+
		\alpha w^{p/2-1}\ip{A\nabla Z,\nabla Z}\big)\\
		&\ge\alpha e^{\alpha Z}\big(c-C^2/(4a\alpha)\big)
		\ge 100 e^{\alpha Z}.
	\end{align*}
	On $B_{1/10}(x)$ put $W=(e^{\alpha Z}-e^{\alpha/(2p)})_+$.
	Extend the coefficient of $\mathcal L_p$ by $I$ off $\{W>0\}$.
	For a smooth convex approximation $\phi_\epsilon$ to
	$(s-e^{\alpha/(2p)})_+$ vanishing below the cutoff, we have
	\[
		\mathcal L_p(\phi_\epsilon(e^{\alpha Z}))
		\ge\phi_\epsilon'(e^{\alpha Z})\,\mathcal L_p(e^{\alpha Z})
		\ge100\phi_\epsilon(e^{\alpha Z})
	\]
	on the active set. Its closure in $\overline B_{1/10}(x)$ lies
	in $\{w\ge c\}$, where the first derivatives are bounded for each
	fixed solution. Taking $0\le\phi_\epsilon'\le1$ gives convergence
	in $H^1$ by dominated convergence, since the gradient vanishes
	a.e. on the cutoff level. Thus $W$ satisfies Lemma~\ref{drop},
	which is impossible since
	$W(x)=e^{\alpha/p}-e^{\alpha/(2p)}>0$ and $\sup W=W(x)+o(1)$.
	Finally apply \eqref{conditionaleq} to $u+\epsilon$ with source
	$s\mapsto f(s-\epsilon)$ and $D^p=B\epsilon^{1-p}$.
	At each point $x$ take $\epsilon=u(x)$ to obtain \eqref{shifted}.
\end{proof}

\subsection{Two integral inequalities}
\begin{lemma}\label{test}
	For any positive solution of \eqref{equation} in an open set
	$\Omega$ and any nonnegative Lipschitz function $\eta$ compactly
	supported in $\Omega$,
	\begin{equation}\label{picone}
		\int_\Omega H(u)\eta^p\,\dd V\le\int_\Omega|\nabla\eta|^p\,\dd V.
	\end{equation}
\end{lemma}

\begin{proof}
	By positivity, $\eta^p u^{1-p}$ is an admissible test. Since
	\[
		\nabla(\eta^pu^{1-p})=p\eta^{p-1}u^{1-p}\nabla\eta
		-(p-1)\eta^pu^{-p}\nabla u,
	\]
	we obtain
	\begin{align*}
		\int_\Omega H(u)\eta^p\,\dd V
		&\le\int_\Omega
		\left(p(\eta|\nabla\log u|)^{p-1}|\nabla\eta|
		-(p-1)(\eta|\nabla\log u|)^p\right)\dd V\\
		&\le\int_\Omega |\nabla\eta|^p\,\dd V.
	\end{align*}
\end{proof}

For continuous $h\ge0$ on $[0,R]$ put
\begin{equation}\label{integral}
	I_k(h,R)=\int_0^R\left[\int_0^t
	\left(\frac{S_k(s)}{S_k(t)}\right)^{n-1}h(s)\,\dd s
	\right]^{1/(p-1)}\,\dd t .
\end{equation}
For $0<s<t$, $S_k(s)/S_k(t)$ is strictly decreasing in $k\ge0$.
Indeed $S_k'/S_k=k\coth(kt)$ is strictly increasing in $k$ at
each $t>0$, since $\sinh(kt)\cosh(kt)>kt$. Integrate from $s$ to $t$
and exponentiate to obtain the assertion. In particular,
\begin{equation}\label{strictI}
	I_K(h,R)>I_k(h,R)\qquad(k>K,\ h>0,\ R>0).
\end{equation}

\begin{lemma}\label{ball}
	Let $u$ solve \eqref{equation} in a neighborhood of
	$\overline B_R(o)$ with $\partial B_R(o)\ne\emptyset$. If
	$f(u(x))\ge h(r(x))$ and $r(x)=d_g(o,x)$, then under \eqref{Ric}
	\begin{equation}\label{lower}
		u(o)-\min_{\partial B_R(o)}u\ge I_K(h,R).
	\end{equation}
\end{lemma}

\begin{proof}
	Put $J(t)=I_K(h,t)$, $q=(J')^{p-1}$. We have $q(0)=0$,
	$q(t)=O(t)$ at zero and
	$q'+(n-1)(S_K'/S_K)q=h$. The weak Laplacian comparison for
	$r$ (see \cite{Pet}) gives
	\[
		\Delta_p J(r)=\Div(q(r)\nabla r)
		\le q'(r)+(n-1)\frac{S_K'(r)}{S_K(r)}q(r)=h(r).
	\]
	In geodesic polar coordinates integration by parts up to the cut
	time contributes a nonpositive boundary term to this divergence.
	The inner boundary term is $O(t^n)$ at $r=t\downarrow0$.
	Thus $\min_{\partial B_R(o)}u+J(R)-J(r)$ is a subsolution.
	Testing the difference with its positive excess over $u+\epsilon$
	and letting $\epsilon\downarrow0$ proves \eqref{lower} by
	monotonicity of $X\mapsto|X|^{p-2}X$.
\end{proof}

\subsection{The critical power and the exponential source}
\begin{proposition}[Critical power and exponential source]\label{small}
	Let $(M^n,g)$ be a complete connected Riemannian manifold without
	boundary, $n\ge2$. Let $p>1$, $o\in M$, $R>0$, $K\ge0$ and $KR\le1$.
	Suppose that $\Ric_g\ge-(n-1)K^2g$ on $B_{6R}(o)$ and $u$ is a
	positive $C^1$ weak solution of $-\Delta_pu=f(u)$ on $B_{2R}(o)$.
	Consider either of the following pairs
	\[
		\begin{array}{lll}
			f(s)=s^{p^*-1},&m(s)=s^{p/(n-p)},&1<p<n,\\
			f(s)=e^s,&m(s)=e^{s/p},&p>1 .
		\end{array}
	\]
	There are $\varepsilon,C>0$ depending only on $n,p$ such that
	\begin{equation}\label{smallest}
		\frac{R^n}{|B_{2R}(o)|}\int_{B_{2R}(o)}m(u)^n\,\dd V\le\varepsilon
		\quad\Longrightarrow\quad
		\sup_{B_R(o)}\big(|\nabla\log u|+m(u)\big)\le C/R .
	\end{equation}
	For the exponential source the bound for $m(u)$ holds also for
	real-valued solutions.
\end{proposition}

\begin{remark}
	The two densities are $u^{p^*}$ and $e^{nu/p}$. When $p=n$,
	the latter is the source itself. In 2026, Catino, Monticelli and
	Roncoroni \cite{CMR} and Cai \cite{Cai} studied $-\Delta_nu=e^u$
	under asymptotic hypotheses. For positive $u$ we have $e^u\ge1$,
	which excludes entire solutions under \eqref{Ric} by
	Proposition~\ref{obstruction}.
\end{remark}

\begin{proof}[Proof of Proposition~\ref{small}]
	Maximize $(7R/4-d_g(o,x))m(u(x))$ on $\overline B_{7R/4}(o)$.
	At a maximizing point $x$ set $l=7R/4-d_g(o,x)$,
	$b=u(x)$ and $\mu=m(b)$. Suppose $l\mu>4$. Then $m(u)\le2\mu$
	on $B_{2/\mu}(x)$. In the power case $H(u)=m(u)^p$, so
	\eqref{conditionaleq} gives $|\nabla\log u|\le C\mu$ on
	$B_{1/\mu}(x)$ and hence $u\ge c b$ there.
	In the exponential case $u\le b+p\log 2$. The positive function
	$V=1+b+p\log2-u\ge1$ satisfies
	\[
		-\Delta_p V=-e^{1+b+p\log2-V},\qquad
		|{\Delta_p V}|/V^{p-1}\le 2^p\mu^p.
	\]
	Thus $|\nabla\log V|\le C\mu$ on $B_{1/\mu}(x)$. Integrating
	from $x$ gives $V\le C$, hence $u\ge b-C$ there. In either case
	$m(u)\ge c\mu$ on this ball. Since
	$B_{2R}(o)\subset B_{4R}(x)\subset B_{6R}(o)$, volume comparison
	gives
	\[
		\frac{R^n}{|B_{2R}(o)|}\int_{B_{2R}(o)}m(u)^n\,\dd V
		\ge c(R\mu)^n\frac{|B_{1/\mu}(x)|}{|B_{4R}(x)|}\ge c(n,p)>0 .
	\]
	Choose $\varepsilon$ smaller than this constant. Then $l\mu\le4$
	and $m(u)\le16/R$ on $B_{3R/2}(o)$.
	For the power apply \eqref{conditionaleq}. For $f=e^u$, $u>0$,
	Lemma~\ref{ball} on balls of radius $R/4$ gives
	$u\ge I_K(1,R/4)\ge cR^{p/(p-1)}$ on $B_{3R/2}(o)$.
	Consequently $H(u)\le C_p(u^{1-p}+e^u)\le C R^{-p}$ there.
	Apply \eqref{conditionaleq} with radius $R/4$ about each point of
	$B_R(o)$.
\end{proof}

\section{Local gradient and height estimates}\label{localproof}

\subsection{Comparison at a regular point}

We derive the differential equation for a comparison at a prescribed
height. In this subsection $u=U(v)$, where $U$ is any $C^3$
function with $U'<0$ on the interval considered. Define
\[
	B(t)=\frac{f(U(t))}{|U'(t)|^{p-1}},\qquad
	h(t)=B(t)-(p-1)\frac{U''(t)}{U'(t)} .
\]
Only in the calculations below, $h$ and $B$ are evaluated at $v$.

\begin{lemma}\label{contactlem}
	Let $u$ solve \eqref{equation}, $v=U^{-1}(u)$, $w=|\nabla v|^2$.
	Then at each regular point
	\begin{equation}\label{inverse}
		\Delta_pv=h w^{p/2}+B(1-w^{p/2}).
	\end{equation}
	At a local maximum of $w$ with $w=1$,
	\begin{align}\label{contact}
		0\ge\frac12\mathcal L_pw
		&=\sum_{i,j=2}^n\left(v_{ij}-\frac{h}{n-1}\delta_{ij}\right)^2
		+\Ric(\nabla v,\nabla v)+(n-1)K^2\notag\\
		&\quad+h'+\frac{h^2}{n-1}-(n-1)K^2 .
	\end{align}
\end{lemma}

\begin{proof}
	Since $\nabla u=U'\nabla v$ and $U'<0$, we have
	\begin{align*}
		|\nabla u|^{p-2}\nabla u
		&=-|U'|^{p-1}w^{p/2-1}\nabla v,\\
		f(u)&=\Div(|U'|^{p-1}w^{p/2-1}\nabla v)\\
		&=|U'|^{p-1}\Delta_pv-(p-1)|U'|^{p-2}U'' w^{p/2}.
	\end{align*}
	Dividing by $|U'|^{p-1}$ yields \eqref{inverse}. In the frame
	of Lemma~\ref{bochner} it follows that
	\begin{align}\label{ttrace}
		\sum_{i=2}^n v_{ii}
		&=w^{1-p/2}\Delta_pv-(p-1)v_{11}\notag\\
		&=hw+B(w^{1-p/2}-w)-(p-1)v_{11}.
	\end{align}
	Differentiating \eqref{inverse} and using
	$\ip{\nabla v,\nabla w}=2wv_{11}$ gives
	\begin{align}
		\nabla\Delta_p v
		&=\big[h'w^{p/2}+B'(1-w^{p/2})\big]\nabla v
		+\frac p2(h-B)w^{\frac p2-1}\nabla w,\notag\\
		w^{1-\frac p2}\ip{\nabla v,\nabla\Delta_p v}
		&=h'w^2+B'(w^{2-\frac p2}-w^2)+p(h-B)wv_{11}.\label{derinverse}
	\end{align}
	By \eqref{boch1} we obtain the identity
	\begin{align}\label{inboch}
		\frac12 w^{1-\frac p2}\mathcal L_pw
		&=(p-1)v_{11}^2+p\sum_{i=2}^n v_{1i}^2+\sum_{i,j=2}^n v_{ij}^2
		+\Ric(\nabla v,\nabla v)\notag\\
		&\quad+h'w^2+B'(w^{2-\frac p2}-w^2)+p(h-B)wv_{11}.
	\end{align}
	At the maximum $w_i=2w^{1/2}v_{1i}=0$ for all $i$. Hence
	$\sum_{i=2}^n v_{ii}=h$ and
	\[
		\sum_{i,j=2}^n v_{ij}^2
		=\sum_{i,j=2}^n\left(v_{ij}-\frac{h}{n-1}\delta_{ij}\right)^2
		+\frac{h^2}{n-1}.
	\]
	Substitution into \eqref{inboch} proves \eqref{contact}.
\end{proof}

In \eqref{contact} the tangential square and the curvature excess
are nonnegative. The limiting choice of the remaining coefficient
is therefore
\[
	h'+\frac{h^2}{n-1}=(n-1)K^2.
\]
If $h=(n-1)S'/S$, this is $S''=K^2S$. At a smooth center the
area of a sphere of radius $t$ is asymptotic to
$|\mathbb S^{n-1}|t^{n-1}$. The corresponding normalization is
$S(0)=0$, $S'(0)=1$, which selects $S_K$. Equivalently, for a
decreasing radial solution with center value $b$, the flux gives
\[
	|U'(t)|^{p-1}\sim f(b)\frac{|B_t|}{|\partial B_t|}
	\sim\frac{f(b)}{n}t .
\]
A bounded $h$ at zero would instead give
$(|U'|^{p-1})'=f(U)-h|U'|^{p-1}\to f(b)$.
With $S=S_K$ the equation for $U$ is precisely \eqref{radial}.

\begin{lemma}\label{nearcontact}
	Assume \eqref{Ric} and take $U=U_{k,b}$, $k\ge K$, in
	Lemma~\ref{contactlem}. Where $1/2\le w\le3/2$ one has
	\begin{equation}\label{strict}
		\frac12 w^{1-\frac p2}\mathcal L_pw
		\ge(n-1)(k^2-K^2)-C(|w-1|+|\nabla w|).
	\end{equation}
	The constant depends only on $n,p$ and upper bounds for
	$K,|h|,|h'|,B,|B'|$.
\end{lemma}

\begin{proof}
	Equation \eqref{radial} gives $h=(n-1)S_k'/S_k$. Consequently
	\[
		h'=(n-1)\left(k^2-\frac{(S_k')^2}{S_k^2}\right),
		\qquad h'+\frac{h^2}{n-1}=(n-1)k^2 .
	\]
	Expanding a square and using \eqref{ttrace}, we obtain
	\begin{align*}
		\sum_{i,j=2}^n v_{ij}^2
		&\ge\frac{2h}{n-1}\sum_{i=2}^n v_{ii}-\frac{h^2}{n-1}\\
		&=\frac{h^2}{n-1}+\frac{2h}{n-1}
		\big(h(w-1)+B(w^{1-p/2}-w)-(p-1)v_{11}\big).
	\end{align*}
	Use $2w^{1/2}|v_{11}|\le|\nabla w|$ and
	\[
		|w^{1-p/2}-w|+|w^{2-p/2}-w^2|+|w^2-1|\le C(p)|w-1|.
	\]
	By \eqref{inboch}, the left hand side of \eqref{strict} is at
	least $h^2/(n-1)+h'-(n-1)K^2-C(|w-1|+|\nabla w|)$.
\end{proof}

\subsection{The initial value problem}
We first record which assumptions survive a change of scale.
Let $f_j$ satisfy Theorem~\ref{local} with fixed $A_0,L,\beta$
and possibly varying $\sigma_j,D_j$. Suppose
$b_j>\sigma_j$, $D_j/H_j(b_j)^{1/p}\to0$, where
$H_j(s)=f_j(s)/s^{p-1}$. Then
\begin{equation}\label{compactf}
	\sigma_j/b_j\longrightarrow0,\qquad
	\frac{f_j(b_j s)}{f_j(b_j)}\longrightarrow f_\infty(s)
	\quad\text{locally uniformly on }(0,\infty)
\end{equation}
after passage to a subsequence. Indeed, if $\sigma_j>0$ then
$H_j(b_j)\le A_0(b_j/\sigma_j)^\beta D_j^p$.
For $\sigma_j/b_j<s\le1$ and $t\ge1$ we have
\[
	A_0^{-1}s^{p-1+\beta}\le\frac{f_j(b_js)}{f_j(b_j)}\le1,\qquad
	1\le\frac{f_j(b_jt)}{f_j(b_j)}\le A_0t^{p-1+\beta}.
\]
On compact subintervals of $(0,\infty)$, \eqref{hyp} gives uniform
Lipschitz bounds. By monotonicity the normalized sources are bounded
by one on $[0,1]$, so convergence also holds in $L^1([0,T])$ for
each $T>0$. Extend $f_\infty$ by its right limit at zero. It is
positive on $(0,\infty)$, nondecreasing, equals one at one and satisfies
\eqref{ratio} and \eqref{pohoass} with $\sigma=0$. The inequality
$sf_\infty'\le Lf_\infty$ holds a.e. since $s^{-L}f_\infty(s)$ is
nonincreasing. The same argument applies to dilations of this limit.

\begin{lemma}\label{ode}
	Let $f$ be continuous and nondecreasing on $[0,\infty)$, positive
	and locally Lipschitz on $(0,\infty)$. Problem
	\eqref{radial} has a unique positive branch. It is strictly
	decreasing for $t>0$ and either reaches zero with negative
	derivative at a finite time or tends to zero at infinity.
	For sources converging locally uniformly on $(0,\infty)$
	with uniform Lipschitz bounds on compact subintervals there,
	the profile and its derivative depend continuously on $b,k,f$
	on compact intervals of positivity. A finite first zero persists
	under small perturbations and the speed $-U'(U^{-1}(s))$ then
	depends continuously on the data down to $s=0$.
\end{lemma}

\begin{proof}
	Integrate \eqref{radial} from zero to $t$ and put $Y=-U'$.
	On the decreasing branch we obtain
	\begin{align}
		Y(t)^{p-1}&=\int_0^t
		\left(\frac{S_k(r)}{S_k(t)}\right)^{n-1}f(U(r))\,\dd r,
		& U(t)&=b-\int_0^t Y(r)\,\dd r .\label{flux}
	\end{align}
	On $b/2\le U\le b$ the integral defining $Y^{p-1}$ lies
	between $ct$ and $Ct$ for small $t$. For two trial functions
	$U_1,U_2$ the difference of these integrals is bounded by
	$Ct\sup_{[0,t]}|U_1-U_2|$. Hence
	\[
		|Y_1(t)-Y_2(t)|\le Ct^{1/(p-1)}
		\sup_{[0,t]}|U_1-U_2|.
	\]
	The map given by the second formula in \eqref{flux} is a
	contraction for small time, uniformly for nearby data satisfying
	the stated bounds. To compute the leading term, write
	\[
		\frac{Y(t)^{p-1}}t=\int_0^1
		\left(\frac{S_k(t\sigma)}{S_k(t)}\right)^{n-1}
		f(U(t\sigma))\,\dd\sigma
		\longrightarrow f(b)\int_0^1\sigma^{n-1}\,\dd\sigma .
	\]
	Hence, by integration,
	\begin{equation}\label{pole}
		Y^{p-1}=\frac{f(b)}n t+o(t),\qquad
		b-U(t)=\frac{p-1}p\left(\frac{f(b)}n\right)^{1/(p-1)}
		t^{p/(p-1)}(1+o(1)).
	\end{equation}
	In particular the radial extension is $C^1$ and solves the equation
	weakly at the pole since the inner flux is $O(t^n)$.
	Thereafter $Y>0$ by \eqref{flux}, and $Y^{p-1}\le t f(b)$.
	At a finite zero $Y$ has a positive limit. With $s=U(t)$ the
	system is
	\[
		\frac{\dd t}{\dd s}=-\frac1Y,\qquad
		\frac{\dd Y^{p-1}}{\dd s}
		=\frac{(n-1)(S_k'/S_k)Y^{p-1}-f(s)}{Y}.
	\]
	Near the first zero, $Y$ stays bounded away from zero. The system
	is uniformly Lipschitz in $(t,Y^{p-1})$ there for nearby data.
	Monotonicity gives convergence of the sources in $L^1([0,s_0])$
	for any fixed $s_0>0$. Starting at a small positive height $s_0$,
	Gronwall's inequality gives uniform convergence of both variables
	down to $s=0$, including the first zero time. Finally, a
	positive limit at infinity would give $Y^{p-1}\ge c>0$ by
	integrating over $[t-1,t]$ in \eqref{flux}. This is impossible.
\end{proof}

\begin{lemma}[The Euclidean radial equation]\label{cross}
	Let $f$ be as in Lemma~\ref{ode} and satisfy \eqref{ratio}
	and \eqref{pohoass} with $\sigma=0$ and
	$0<\beta<p^*-p$. For every $b>0$ the solution $U_{0,b}$
	has a finite first zero.
\end{lemma}

\begin{proof}
	Suppose $V=U_{0,b}$ is positive on $[0,\infty)$ and put
	$Y=|V'|$. Since $r^{n-1}Y^{p-1}$ is increasing and $f(V)$
	is decreasing,
	\[
		Y^{p-1}\ge\frac rn f(V),\qquad
		V(r)\ge\int_r^{2r}Y(t)\,\dd t
		\ge Y(r)\int_r^{2r}(r/t)^{(n-1)/(p-1)}\,\dd t\ge crY(r).
	\]
	Thus $H(V)\le Cr^{-p}$ and $H(V)\ge A_0^{-1}H(b)(V/b)^\beta$,
	whence $V\le Cr^{-p/\beta}$. Since $J(s)\le sf(s)$, consider
	\[
		P(r)=r^n\left(\frac{p-1}pY^p+J(V)\right)
		-\frac{n-p}p r^{n-1}VY^{p-1}.
	\]
	The two derivative formulas are
	\begin{align*}
		\left(\frac{p-1}pY^p+J(V)\right)'
		&=Y\big((Y^{p-1})'-f(V)\big)=-\frac{n-1}rY^p,\\
		(r^{n-1}VY^{p-1})'&=r^{n-1}(Vf(V)-Y^p).
	\end{align*}
	Consequently
	\begin{equation}\label{poho}
		P'=r^{n-1}\left(nJ(V)-\frac{n-p}p Vf(V)\right)\ge0.
	\end{equation}
	On the other hand, $P(0)=0$ and
	\[
		|P(r)|\le Cr^{n-p}V^p\le Cr^{n-p-p^2/\beta}\to0 ,
	\]
	since $p+\beta<p^*$ for $p<n$. Thus $P\equiv0$, impossible
	for $p\ge n$. For $p<n$ we obtain $sJ'(s)=p^*J(s)$ for
	$0<s\le b$. It follows that $H(s)=C s^{p^*-p}$ there, contrary
	to \eqref{ratio} with $t=b$ and $s\downarrow0$.
\end{proof}

\begin{lemma}[Large initial values]\label{largeinitial}
	Let $f$ satisfy Theorem~\ref{local} and $H(+\infty)=\infty$,
	with $k$ in a bounded interval. Alternatively, let $k=0$ and
	$f$ satisfy the limiting assumptions after \eqref{compactf}.
	For every sufficiently large $b$ the first zero is finite and,
	for each fixed $a>0$,
	\begin{equation}\label{speedlarge}
		\min_{0\le s\le a}|U_{k,b}'(U_{k,b}^{-1}(s))|
		\longrightarrow\infty\qquad(b\to\infty).
	\end{equation}
\end{lemma}

\begin{proof}
	Put $\mu=H(b)^{1/p}$ and $V(t)=b^{-1}U_{k,b}(t/\mu)$. Since
	\[
		S_k(t/\mu)=\mu^{-1}S_{k/\mu}(t),\qquad
		|V'(t)|=\frac{|U_{k,b}'(t/\mu)|}{b\mu},
	\]
	the rescaled equation is
	\[
		\big(S_{k/\mu}^{n-1}|V'|^{p-1}\big)'
		=S_{k/\mu}^{n-1}\frac{f(bV)}{b^{p-1}\mu^p}
		=S_{k/\mu}^{n-1}\frac{f(bV)}{f(b)},\quad V(0)=1,\quad V'(0)=0 .
	\]
	In both cases $k/\mu\to0$ and $b\mu=(bf(b))^{1/p}\to\infty$.
	By \eqref{compactf}, every sequence has a subsequence with a
	limiting source satisfying Lemma~\ref{cross}.
	The limiting Euclidean solution reaches zero with nonzero
	derivative. By Lemma~\ref{ode},
	\[
		\min_{0\le s\le a}|U_{k,b}'(U_{k,b}^{-1}(s))|
		=b\mu\min_{0\le \sigma\le a/b}|V'(V^{-1}(\sigma))|
		\ge c b\mu
	\]
	along this subsequence for all sufficiently large $b$. This
	proves both assertions.
\end{proof}

\begin{proposition}[An obstruction to a uniform bound]\label{obstruction}
	Consider the Euclidean estimate
	\begin{equation}\label{unscaled}
		\sup_{B_R}(|\nabla\log u|+H(u)^{1/p})\le C/R
		\quad\text{for all positive solutions on }B_{2R}.
	\end{equation}
	For $f$ as in Lemma~\ref{ode}, \eqref{unscaled} requires
	$\sup_{s>0}sf(s)/J(s)<\infty$. For $f(s)=e^s$, even the logarithmic
	gradient estimate alone fails. There is no positive entire solution
	for this source under \eqref{Ric}.
\end{proposition}

\begin{proof}
	The energy identity preceding \eqref{poho} gives
	$|U_{0,b}'|^p\le pJ(b)/(p-1)$. Thus we may take
	$R=b((p-1)/(pJ(b)))^{1/p}/3$ in \eqref{unscaled}. At the center
	\[
		C^p\ge R^p H(b)=\frac{p-1}{3^p p}\frac{bf(b)}{J(b)}.
	\]
	For $e^s$ the last ratio grows like $b$. If $u$ were positive
	and entire, Lemma~\ref{ball} would give $u(o)\ge I_K(1,R)$ for
	all $R$. In \eqref{integral} the inner integral is bounded below
	for $t\ge1$ by integrating over $[t-1/2,t]$, a contradiction.
	A closed manifold is excluded by testing with one.

	Even $R|\nabla\log u|$ alone is unbounded for the exponential.
	Let $V$ be the Euclidean radial solution with $V(0)=V'(0)=0$
	and source $e^V$, allowing negative values. The flux gives
	$r e^{V(r)}/n\le |V'|^{p-1}\le r/n$, so $V$ exists globally.
	Integrating $(e^{-V/(p-1)})'\ge c r^{1/(p-1)}$ yields
	$e^V\le C(1+r)^{-p}$. Consequently
	\[
		|V'|^{p-1}\le C r^{1-n}\int_0^r t^{n-1}(1+t)^{-p}\,\dd t\to0 .
	\]
	Put $b=-V(T)=o(T)$, $u(r)=b+V(e^{b/p}r)$ and
	$R=T e^{-b/p}/3$. Then $u>0$ on $B_{2R}$ and
	$R|(\log u)'(e^{-b/p})|=T|V'(1)|/[3(b+V(1))]\to\infty$.
\end{proof}

\subsection{Comparison on expanding balls}
We now pass from \eqref{strict} to a comparison without an attained
maximum. For varying sources we write $U^j_{k,b}$ for the solution
of \eqref{radial} with $f$ replaced by $f_j$.

\begin{lemma}\label{continuation}
	Let $u_j$ be positive solutions on $B_{R_j}(o_j)$, $R_j\to\infty$,
	with curvature parameters $K_j\to K$. Let $f_j$ be positive,
	nondecreasing and $C^2$ on $(0,\infty)$, continuous at zero,
	with uniform Lipschitz bounds on compact subintervals of
	$(0,\infty)$. Assume $f_j\to f$ locally uniformly on $(0,\infty)$,
	where $f>0$ there and $f(0)=f(0+)$. Suppose on these balls
	\begin{equation}\label{seq}
		u_j\le a+o(1),\qquad |\nabla u_j|\le C_0u_j^{1/p},\qquad a>0 .
	\end{equation}
	Fix $k>K$ and $D>a$. Assume the limiting profiles $U_{k,b}$
	reach zero in finite time for $a<b\le D$, and
	\begin{equation}\label{start}
		\min_{0\le s\le a}|U_{k,D}'(U_{k,D}^{-1}(s))|>C_0 a^{1/p} .
	\end{equation}
	Then for each $b\in(a,D]$,
	\begin{equation}\label{Q}
		Q(b):=\sup_{m\in\mathbb N}\limsup_{j\to\infty}
		\sup_{B_m(o_j)}|\nabla (U^j_{k,b})^{-1}(u_j)|^2<1 .
	\end{equation}
\end{lemma}

\begin{proof}
	Fix a compact interval $I\subset(a,D]$ and
	$\epsilon=(\min I-a)/2$. If $b_j\to b$ in $I$ and
	$s_j\to s$ in $[0,a+\epsilon]$, Lemma~\ref{ode} gives
	\[
		|(U^j_{k,b_j})'((U^j_{k,b_j})^{-1}(s_j))|
		\longrightarrow |U_{k,b}'(U_{k,b}^{-1}(s))|>0 .
	\]
	This includes $s=0$. Compactness gives uniform convergence of the
	speeds on the product and a common positive lower bound.
	Since $|\nabla u_j|\le C_0(a+o(1))^{1/p}$, the functions
	\[
		w_{j,b}=\frac{|\nabla u_j|^2}
		{|(U^j_{k,b})'((U^j_{k,b})^{-1}(u_j))|^2}
	\]
	are equicontinuous in $b$ there for all sufficiently large $j$.
	The modulus of continuity is independent of $m$. Thus $Q$
	is continuous, and $Q(D)<1$ by \eqref{start}.

	Suppose $Q(b)=1$ at some $b$. For each integer $l$ choose $m_l$
	with the limsup in \eqref{Q} larger than $1-1/l$. Passing to
	indices $j_l$ sufficiently large and writing $w=w_{j_l,b}$, we
	obtain points $x_l\in B_{m_l}(o_{j_l})$ such that
	\begin{equation}\label{seqmax}
		w(x_l)>1-2/l,\qquad
		\sup_{B_{m_l+10}(o_{j_l})}w\le1+1/l .
	\end{equation}
	The second bound follows from the limsup for $m_l+10$.
	On $\{w>1/2\}$, the speed lower bound and \eqref{seq} give
	$u_{j_l}\ge c_b>0$ (the case $C_0=0$ is immediate).
	Hence $v=(U^{j_l}_{k,b})^{-1}(u_{j_l})$ stays in a compact
	interval away from zero. The bounds in \eqref{strict} are uniform
	by the local bounds for $f_j'$ and the identity
	\[
		B'=\frac{f_{j_l}'(U)U'}{|U'|^{p-1}}-(p-1)B\frac{U''}{U'} .
	\]
	For large $l$ one has $k^2-K_{j_l}^2\ge(k^2-K^2)/2$.
	By Lemma~\ref{nearcontact} we have, for some $1/2<\tau_0<1$
	sufficiently close to one and all large $l$,
	\[
		\mathcal L_p w\ge c-C|\nabla w|\quad(w>\tau_0),\qquad
		T=w^{\frac p2-1}A ,
	\]
	where $c>0$ and $a_0 I\le T\le b_0 I$ for fixed $a_0,b_0>0$.
	Extend $T$ by $I$ outside this set, adjusting $a_0,b_0$ if needed.
	For $Z=\exp(\alpha(w-1))$ we have
	\begin{align*}
		\mathcal L_p Z
		&=\alpha Z\mathcal L_p w+\alpha^2 Z\ip{T\nabla w,\nabla w}\\
		&\ge\alpha Z(c-C|\nabla w|+\alpha a_0|\nabla w|^2)\\
		&\ge\alpha Z\left(c-\frac{C^2}{4\alpha a_0}\right)
		\ge\frac{\alpha c}{2}Z
	\end{align*}
	on $w>\tau_0$ if $\alpha$ is sufficiently large.
	Fix $0<r<1$ with $K_{j_l}r\le1$. Choose
	$\tau_0<\tau<1$ so close to one that for all large $l$
	\[
		r^{-2}\big(e^{\alpha/l}-e^{\alpha(\tau-1)}\big)
		\le\frac{\alpha c}2 e^{\alpha(\tau-1)} .
	\]
	For $W=(Z-e^{\alpha(\tau-1)})_+$ the active set has closure
	in $\{w\ge\tau\}$ on $\overline B_r(x_l)$. The convex truncation
	in Proposition~\ref{conditional} gives $W\in H^1(B_r(x_l))$
	and $\Div(T\nabla W)\ge r^{-2}W$ weakly. Lemma~\ref{drop}
	and \eqref{seqmax} give
	\[
		e^{-2\alpha/l}-e^{\alpha(\tau-1)}
		\le(1-\theta)(e^{\alpha/l}-e^{\alpha(\tau-1)}).
	\]
	As $l\to\infty$ the left hand side tends to a strictly positive
	number, while the right hand side tends to $1-\theta$ times
	that number. Thus $Q$ never takes the value one. Since $Q(D)<1$,
	continuity proves \eqref{Q} throughout $(a,D]$.
\end{proof}

\begin{proposition}\label{exclude}
	Under the assumptions of Lemma~\ref{continuation}, suppose
	$u_j(o_j)\to a$. Then $U_{k,a}$ cannot have a finite first zero.
\end{proposition}

\begin{proof}
	Assume that $V=U_{k,a}$ has a finite first zero, and fix $R>0$
	smaller than this zero. For fixed $b>a$ close to $a$, set
	$t_j=(U^j_{k,b})^{-1}(u_j(o_j))$. By Lemma~\ref{ode},
	\[
		\lim_{j\to\infty}t_j=U_{k,b}^{-1}(a),
		\qquad \lim_{b\downarrow a}U_{k,b}^{-1}(a)=0 .
	\]
	For the second limit one may fix any small $\delta>0$ and use
	$U_{k,b}(\delta)\to V(\delta)<a$. In particular $t_j+R$ lies
	before the first zero of $U^j_{k,b}$ if $b$ is close enough to $a$
	and $j$ is large. By \eqref{Q}, for all large $j$,
	$|\nabla (U^j_{k,b})^{-1}(u_j)|\le1$ on $B_{R+1}(o_j)$.
	Integration along minimizing geodesics and monotonicity give
	\[
		(U^j_{k,b})^{-1}(u_j(x))\le t_j+d_g(o_j,x),\qquad
		u_j(x)\ge U^j_{k,b}(t_j+d_g(o_j,x)).
	\]
	For $0<\epsilon<V(R)$ choose $b$ close to $a$ and then $j$
	sufficiently large. By uniform convergence on $[0,R]$ we get
	$u_j(x)\ge V(d_g(o_j,x))-\epsilon$ on $\overline B_R(o_j)$.
	The boundary is nonempty, since otherwise the larger ball would
	contain a closed manifold and testing by one would give
	$0=\int f_j(u_j)\,\dd V>0$.
	Using Lemma~\ref{ball}, we obtain
	\begin{align*}
		u_j(o_j)-V(R)+\epsilon
		&\ge u_j(o_j)-\min_{\partial B_R(o_j)}u_j\\
		&\ge I_{K_j}(f_j(V-\epsilon),R).
	\end{align*}
	First let $j\to\infty$ and then $\epsilon\downarrow0$ in
	\eqref{integral}. The integrands are bounded on $[0,R]$.
	By \eqref{strictI} and \eqref{flux} we conclude
	\[
		a-V(R)\ge I_K(f(V),R)>I_k(f(V),R)=a-V(R),
	\]
	a contradiction.
\end{proof}

\subsection{The bound for the source term}

Let $\gamma=(n-1)/(p-1)$. Since $-\Delta_pu\ge0$, comparison on
an annulus centered at $x$ gives, for $s<r=d_g(x,\cdot)<R$,
\begin{equation}\label{ann}
	u\ge\left(\min_{\partial B_s(x)}u\right)
	\frac{\int_r^R S_K^{-\gamma}\,\dd t}{\int_s^R S_K^{-\gamma}\,\dd t}.
\end{equation}
Indeed the right side has radial flux proportional to $-S_K^{1-n}$
and is a weak subsolution by Laplacian comparison, as in
Lemma~\ref{ball}. We use balls with closure in the domain.

\begin{lemma}\label{selection}
	If the source bound in \eqref{localeq} fails for fixed $n,p,A_0,L,\beta$,
	there are rescaled solutions $u_j$ on $B_{R_j}(o_j)$ with
	$R_j\to\infty$, $K_j\to0$, sources as in \eqref{compactf} and
	\begin{equation}\label{secondsel}
		u_j(o_j)=1,\qquad \sup_{B_{R_j}(o_j)}u_j\le1+o(1),
		\qquad |\nabla u_j|\le C_0 u_j^{1/p}.
	\end{equation}
\end{lemma}

\begin{proof}
	Suppress the index of the sequence. Choose $y\in B_R(o)$ with
	$a=u(y)$ and $rH(a)^{1/p}\to\infty$, where
	$r=\min\{R/8,1/(8K),1/D\}$. Then $a>\sigma$ eventually.
	Maximize $(r-d_g(y,x))^{2\gamma}u(x)$ on $\overline B_r(y)$.
	At a maximizing point $x$ put $l=r-d_g(x,y)$, $b=u(x)$ and
	$\mu=H(b)^{1/p}$. Thus
	\[
		l^{2\gamma} b\ge r^{2\gamma}a,\qquad
		u\le 2^{2\gamma} b\ \text{ on }B_{l/2}(x),\qquad b\ge a.
	\]
	We claim $l\mu\to\infty$. If $l\mu$ stays bounded along a
	subsequence, then $b/a\to\infty$, since
	\[
		l\mu\ge rH(a)^{1/p}(a/b)^{1/(2\gamma)+(p-1)/p}
	\]
	by $f(b)\ge f(a)$. On $B_{l/2}(x)$ we have
	$f(u)\le f(2^{2\gamma}b)\le C f(b)$ by \eqref{ratio}. From
	\eqref{shifted}, on $B_{l/4}(x)$,
	\[
		|\nabla u|\le C\big(b/l+f(b)^{1/p}b^{1/p}\big)
		=C(b/l)(1+l\mu)\le C'b/l .
	\]
	Thus $u\ge b/2$ on $\overline B_{cl}(x)$ for a fixed $0<c<1/4$.
	For large indices $d_g(x,y)>cl$. Apply \eqref{ann} with radii
	$cl,2r$ about $x$. Since $d_g(x,y)<r$, $S_K(t)$ is comparable
	to $t$ on $(0,2r]$ and $B_{2r}(x)\subset B_{2R}(o)$,
	\[
		a\ge\frac b2\frac{\int_r^{2r}S_K(t)^{-\gamma}\,\dd t}
		{\int_{cl}^{2r}S_K(t)^{-\gamma}\,\dd t}
		\ge\frac b4\left(\frac{S_K(cl)}{S_K(2r)}\right)^\gamma
		\ge c_1 b(l/r)^\gamma\ge c_1(ab)^{1/2}.
	\]
	This contradicts $b/a\to\infty$.

	Now $(K+D)/\mu\to0$. Set $\widehat g=\mu^2g$, $\widehat u=u/b$,
	$\widehat f(s)=f(bs)/f(b)$ and $T=(l\mu)^{1/2}$. Then
	\[
		-\Delta_{p,\widehat g}\widehat u=\widehat f(\widehat u),
		\quad\widehat u(x)=1,\quad
		\sup_{B_T(x,\widehat g)}\widehat u\le(1-1/T)^{-2\gamma}
		=1+o(1).
	\]
	Since $\widehat f(\widehat u)\le C$ by monotonicity and
	\eqref{ratio}, \eqref{shifted} gives
	$|\nabla_{\widehat g}\widehat u|\le C_0\widehat u^{1/p}$ on
	$B_{T/2}(x,\widehat g)$. Restoring the indices gives \eqref{secondsel}.
\end{proof}

\begin{proposition}\label{sourceestimate}
	Under the assumptions of Theorem~\ref{local},
	$\sup_{B_R(o)}H(u)^{1/p}\le C(n,p,A_0,L,\beta)(R^{-1}+K+D)$.
\end{proposition}

\begin{proof}
	Take a contradicting sequence as in Lemma~\ref{selection}, with $a=1$.
	By \eqref{compactf}, passing to a subsequence, $f_j\to f$ locally
	uniformly on $(0,\infty)$ with $f(1)=1$.
	By Lemma~\ref{cross}, every $U_{0,b}$ for this source reaches
	zero. By Lemma~\ref{largeinitial} we may fix $D>a$ such that
	\[
		\min_{0\le s\le a}|U_{0,D}'(U_{0,D}^{-1}(s))|>2C_0a.
	\]
	For every $b\in[a,D]$ the first zero persists in a neighborhood
	of $(0,b)$ by Lemma~\ref{ode}. A finite subcover and continuity
	of the speeds yield a single $k>0$ for which \eqref{start} holds
	and every $U_{k,b}$, $a\le b\le D$, has a finite first zero.
	Apply Proposition~\ref{exclude} with $K=0$. It excludes precisely
	the finite first zero of $U_{k,a}$, a contradiction.
\end{proof}

\begin{proof}[Proof of Theorem~\ref{local}]
	Apply Proposition~\ref{sourceestimate} with radius $R/4$ at
	each $y\in B_{3R/2}(o)$, using $B_{R/2}(y)\subset B_{2R}(o)$.
	This bounds $H(u)^{1/p}$ on $B_{3R/2}(o)$ by $C(R^{-1}+K+D)$.
	Apply Proposition~\ref{conditional} with radius $R/4$ at each
	$x\in B_R(o)$ to obtain \eqref{localeq}. When $K=D=0$ let
	$R\to\infty$ and use $H(u)>0$.
\end{proof}

\begin{proof}[Proof of Theorem~\ref{criterion}]
	Assume \textup{(iv)} and take $p<q<p^*$ so close to $p^*$ that
	$\theta\tau^{p^*}\le\tau^q$. For $\tau^j s\le t<\tau^{j+1}s$,
	$j\ge0$, we have $J(t)\le J(\tau^{j+1}s)\le\tau^{(j+1)q}J(s)$.
	Since $J(s)\le sf(s)\le p^*J(s)$,
	\[
		\frac{H(t)}{H(s)}=\frac{tf(t)}{sf(s)}(s/t)^p
		\le p^*\frac{J(t)}{J(s)}(s/t)^p
		\le p^*\tau^q(t/s)^{q-p}.
	\]
	Apply Theorem~\ref{local} with $\sigma=0$, $\beta=q-p$ and $A_0=p^*\tau^q$. This gives \textup{(iii)}
	with $C=C(n,p,L,\tau,\theta)$ and hence \textup{(i)} and \textup{(ii)}.

	Suppose \textup{(iv)} fails. For $j\ge2$ choose $s_j>0$ with
	$J(e^{2j}s_j)\ge(1-1/j)e^{2jp^*}J(s_j)$. Set $b_j=e^js_j$ and
	$g_j(t)=J(b_jt)/J(b_j)$. Since $J(s)/s^{p^*}$ is nonincreasing,
	\[
		(1-1/j)t^{p^*}\le g_j(t)\le(1-1/j)^{-1}t^{p^*}
		\qquad(e^{-j}\le t\le e^j).
	\]
	For $0<h<t$, convexity gives
	\[
		\frac{g_j(t)-g_j(t-h)}h\le g_j'(t)\le
		\frac{g_j(t+h)-g_j(t)}h .
	\]
	Letting $j\to\infty$ and then $h\downarrow0$ gives
	$g_j'(t)\to p^*t^{p^*-1}$ uniformly on compact subintervals of
	$(0,\infty)$. Hence $f(b_jt)/f(b_j)=g_j'(t)/g_j'(1)\to t^{p^*-1}$,
	uniformly also down to zero by monotonicity. The bound $sf'\le Lf$
	gives uniform local Lipschitz bounds away from zero.
	With $\mu_j=H(b_j)^{1/p}$, Lemma~\ref{ode} now gives
	\[
		V_j(r)=b_j^{-1}U_{0,b_j}(r/\mu_j)\longrightarrow
		V(r)=\left(1+\frac{p-1}{n-p}n^{-1/(p-1)}
		r^{p/(p-1)}\right)^{-(n-p)/p}
	\]
	in $C^1([0,2T])$ for every fixed $T>1$. Indeed $V$ solves the
	limiting radial problem with source $V^{p^*-1}$ and $V(0)=1$,
	as direct substitution shows. Thus $U_{0,b_j}$ is positive on
	$B_{2R_j}$ for large $j$, where $R_j=T/\mu_j$. Testing \textup{(i)}
	at radius $1/\mu_j$ or \textup{(ii)} at zero gives, respectively,
	\[
		T|V_j'(1)|/V_j(1)\le C \qquad\text{or}\qquad T\le C.
	\]
	Since $V'(1)\ne0$, first letting $j\to\infty$ and then $T\to\infty$
	contradicts either estimate, even for radial solutions.
\end{proof}

\subsection{Sources with fast growth when \texorpdfstring{$p\ge n$}{p at least n}}
\begin{proposition}\label{fasth}
	Let $p\ge n$, and let $f\in C^2((0,\infty))$ be positive and
	nondecreasing, with $H(+\infty)=\infty$. When $p=n$, assume
	$f'/f\to\alpha\in(0,\infty)$ at infinity. For each fixed $R>0$
	and $KR\le1$, any positive solution on $B_{2R}(o)$ under
	\eqref{Ric} satisfies $u(o)\le C(n,p,f,R)$. For $k$ bounded,
	$U_{k,b}$ has a finite first zero for all sufficiently large $b$
	and \eqref{speedlarge} holds.
\end{proposition}

\begin{proof}
	Put $\gamma=(n-1)/(p-1)$ and use the annular comparison \eqref{ann}.

	\emph{Case $p>n$.} Here $\gamma<1$. Taking $x=o$ and $s\downarrow0$
	in \eqref{ann},
	we find $u\ge\theta u(o)$ on $B_{R/2}(o)$ for some
	$\theta=\theta(n,p)>0$, since $t\le S_K(t)\le(\sinh1)t$.
	Lemma~\ref{test} with a cutoff for $B_{R/4}(o)$ supported in
	$B_{R/2}(o)$ and volume comparison give
	\[
		\inf_{s\ge\theta u(o)}H(s)\le
		(4/R)^p\frac{|B_{R/2}(o)|}{|B_{R/4}(o)|}\le C(n,p)R^{-p}.
	\]
	This bounds $u(o)$. Applied to the radial solution on successively
	smaller fixed balls, it gives $T_b\to0$ uniformly for bounded $k$,
	where $T_b$ is its first zero. By monotonicity of the flux, for
	$t\le T_b$,
	\[
		b-U_{k,b}(t)\le |U_{k,b}'(t)|S_k(t)^\gamma
		\int_0^t S_k(r)^{-\gamma}\,\dd r\le Ct |U_{k,b}'(t)|.
	\]
	At $U_{k,b}(t)\le a$ this proves \eqref{speedlarge}.

	\emph{Case $p=n$.} Suppose along a sequence $u(o)\to\infty$.
	Maximize $(R/2-d_g(o,x))f(u(x))^{1/n}$ on $\overline B_{R/2}(o)$.
	Set $b=u(x)$, $\mu=f(b)^{1/n}$ at a maximizing point. Then
	\[
		b\to\infty,\qquad (R/2-d_g(o,x))\mu\to\infty,\qquad
		\frac{\log\mu}{b}\to\frac\alpha n .
	\]
	On $B_{2/\mu}(x)$ one has $f(u)\le2^n f(b)$, hence $u\le b+C$
	since $f'/f\ge\alpha/2$ at large heights. Apply
	\eqref{conditionaleq} to $1+b+C-u\ge1$ as in Proposition~\ref{small}.
	Integration gives $u\ge b-C_1$ on $B_{1/\mu}(x)$.
	Now $\gamma=1$ and
	\[
		\int_{1/\mu}^R S_K^{-1}\,\dd r=\log(R\mu)+O(1),\qquad
		\int_{1/\mu}^{t/\mu}S_K^{-1}\,\dd r\le\log t .
	\]
	Fix $N>1$. By \eqref{ann}, for $1\le t=\mu r\le e^N$,
	\[
		u\ge (b-C_1)\left(1-\frac{\log t}{\log(R\mu)+O(1)}\right)
		\ge b-C_1-\frac n\alpha\log t-o(1).
	\]
	As $f(b-s)/f(b)\to e^{-\alpha s}$ uniformly for bounded $s$,
	$f(u)\ge c\mu^n t^{-n}$ on this annulus, with $c>0$ independent
	of $N$ once $b$ is sufficiently large depending on $N$. Thus
	\[
		\int_{1/\mu}^{e^N/\mu} S_K(r)^{n-1}\,c\mu^n(\mu r)^{-n}\,\dd r
		\ge c N .
	\]
	Use this forcing on the annulus and zero elsewhere in
	Lemma~\ref{ball}, by approximation from below. It follows that
	\[
		b\ge(cN)^{1/(n-1)}\int_{e^N/\mu}^R S_K(r)^{-1}\,\dd r
		=(cN)^{1/(n-1)}(\log(R\mu)-N+O(1)).
	\]
	Divide by $b$, let $b\to\infty$ and then $N\to\infty$.

	To estimate the speed, put $\mu=f(b)^{1/n}$,
	$V(t)=b-U_{k,b}(t/\mu)$ and $n'=n/(n-1)$. By \eqref{flux},
	\[
		(V'(t))^{n-1}=\int_0^t
		\left(\frac{S_{k/\mu}(r)}{S_{k/\mu}(t)}\right)^{n-1}
		\frac{f(b-V(r))}{f(b)}\,\dd r\le t.
	\]
	Thus $V(t)\le t^{n'}/n'$ while defined, so every fixed interval
	is eventually in its domain. Equicontinuity gives uniform
	subsequential convergence there. As $f(b-s)/f(b)\to e^{-\alpha s}$
	uniformly for bounded $s$, the integral equation gives convergence
	of the derivatives as well, including at zero by the bound above.
	The limit solves
	\[
		(t^{n-1}(V_0')^{n-1})'=t^{n-1}e^{-\alpha V_0},\qquad
		V_0(0)=V_0'(0)=0 .
	\]
	Uniqueness follows by the contraction in Lemma~\ref{ode}. Indeed,
	with $d=\alpha n^{-1/(n-1)}/(n n')$,
	\[
		V_0=\frac n\alpha\log(1+d t^{n'}),\qquad
		t^{n-1}(V_0')^{n-1}=\frac{t^n}{n(1+d t^{n'})^{n-1}},
	\]
	whose derivative is $t^{n-1}(1+d t^{n'})^{-n}$.
	Choose $n/\alpha<c<n n'/\alpha$, then $T$ with
	$TV_0'(T)>c$, and $\delta>0$ so that $c(\alpha/n-\delta)>1$.
	Since $S_{k/\mu}(t)/t\to1$ uniformly for $t\le\mu e^{-\delta b}$,
	monotonicity of $S_{k/\mu}(t)V'(t)$ implies $V'(t)\ge c/t$
	for $T\le t\le\mu e^{-\delta b}$ while $V<b$. But
	$c\log(\mu e^{-\delta b}/T)>b$ for large $b$. Thus
	$T_b\le e^{-\delta b}$, and at each height $0\le s\le a$ we have
	$t=\mu U_{k,b}^{-1}(s)>T$ and
	$|U_{k,b}'(t/\mu)|=\mu V'(t)\ge c e^{\delta b}$.
\end{proof}

\section{Sharp gradient comparison and rigidity}\label{global}

\subsection{The largest initial value}

\begin{proposition}\label{spectralprop}
	If $f$ is positive and $C^2$ on $(0,\infty)$, the existence of
	a positive entire solution under \eqref{Ric} implies
	$\inf_{s>0}H(s)\le((n-1)K/p)^p$.
\end{proposition}

\begin{proof}
	Let $r=d_g(o,\cdot)$. For $\gamma>(n-1)K/p$, volume comparison
	gives $\int_M e^{-p\gamma r}\,\dd V<\infty$. Use
	$\eta=e^{-\gamma r}\xi_R$ in \eqref{picone}, where $\xi_R=1$
	on $B_R(o)$, $\xi_R=0$ outside $B_{2R}(o)$ and
	$|\nabla\xi_R|\le 2/R$. Writing $\lambda_0=\inf H$, letting $R\to\infty$
	gives
	\[
		\lambda_0\int_M e^{-p\gamma r}\,\dd V
		\le \gamma^p\int_M e^{-p\gamma r}\,\dd V.
	\]
	Let $\gamma\downarrow(n-1)K/p$.
\end{proof}

\begin{lemma}\label{bmax}
	Under the assumptions of Theorem~\ref{main}, for each $k\ge K$
	the set of $b>0$ for which $U_{k,b}$ stays positive on
	$[0,\infty)$ contains an interval $(0,\epsilon_k)$ and has a
	finite largest element $b_k$. Moreover
	$\limsup_{k\downarrow K}b_k\le b_K$.
\end{lemma}

\begin{proof}
	For $U=U_{k,b}$ put $z=|U'|/U$ and $m=(n-1)S_k'/S_k$.
	Since $U'=-zU$, equation \eqref{radial} gives
	\begin{align*}
		f(U)&=(|U'|^{p-1})'+m|U'|^{p-1}\\
		&=(U^{p-1}z^{p-1})'+mU^{p-1}z^{p-1}\\
		&=U^{p-1}\big((z^{p-1})'-(p-1)z^p+mz^{p-1}\big).
	\end{align*}
	Thus
	\begin{equation}\label{riccati}
		(z^{p-1})'=H(U)+(p-1)z^p-mz^{p-1},\qquad z(0)=0.
	\end{equation}
	Let $a=(n-1)k/p$. If $\lambda<a^p$, take $b$ so small that
	$\sup_{0<s\le b}H(s)<a^p$. At a first contact with $z=a$ we would have
	\[
		0\le(z^{p-1})'\le \sup_{0<s\le b}H(s)+(p-1)a^p-pa^p<0.
	\]
	Thus $U(t)\ge b e^{-at}$ and the solution stays positive.

	Suppose $\lambda=a^p$. Take $b$ small so $H\ge a^p/2$ on $(0,b]$. Since $U(r)\ge U(t)$ for $r\le t$,
	\eqref{flux} yields
	\[
		z(t)^{p-1}\ge\frac{a^p}2\int_{t-1/2}^t
		\left(\frac{S_k(r)}{S_k(t)}\right)^{n-1}\dd r\ge c^{p-1}>0
		\quad(t\ge1)
	\]
	as long as $U>0$. Hence $U(t)\le Cb e^{-ct}$. Put
	$y(t)=a-\delta/(1+t)$, $0<\delta<a/2$. Since
	$P(s)=a^p+(p-1)s^p-pa s^{p-1}$ has $P(a)=P'(a)=0$,
	\begin{align*}
		(y^{p-1})'&\ge c_1\delta(1+t)^{-2},\\
		H(U)+(p-1)y^p-my^{p-1}
		&\le C b^\varepsilon e^{-c\varepsilon t}+P(y)
		\le C b^\varepsilon e^{-c\varepsilon t}
		+C_1\delta^2(1+t)^{-2}.
	\end{align*}
	First take $C_1\delta<c_1/2$. Since
	$\sup_{t\ge0}(1+t)^2e^{-c\varepsilon t}<\infty$, we can next
	choose $b$ so small that the right hand side of the second
	inequality is strictly less than $c_1\delta(1+t)^{-2}$.
	As $z(0)=0<y(0)$, a first contact would imply
	$(z^{p-1})'\ge(y^{p-1})'$, contrary to \eqref{riccati}.
	Hence $z<y$ and $U(t)\ge b e^{-at}$.

	Lemma~\ref{largeinitial} or Proposition~\ref{fasth} bounds the admissible initial values
	uniformly for $k$ in compact intervals. If $b_j$ are admissible
	for $k_j\to k$ and $b_j\to b>0$, a finite zero of $U_{k,b}$
	would persist for all large $j$ by Lemma~\ref{ode}. Thus $b$
	is admissible. First take $k_j=k$ and let $b_j$ approach the
	supremum. Then take $k_j\downarrow K$ and $b_j=b_{k_j}$. These
	two applications give the maximum and the asserted upper
	semicontinuity, respectively.
\end{proof}

\subsection{Comparison at a prescribed height}

\begin{proposition}\label{heightbound}
	Under the assumptions of Theorem~\ref{main}, for every $k>K$
	we have $\sup_M u\le b_k$. Consequently $\sup_M u\le b_K$.
\end{proposition}

\begin{proof}
	By Theorem~\ref{local} or Proposition~\ref{fasth} applied on
	fixed balls about arbitrary points, $a=\sup_M u<\infty$.
	In the first case we use $H(+\infty)=\infty$.
	As $H$ is bounded on $(0,a]$, \eqref{conditionaleq} gives
	$\sup_M|\nabla\log u|<\infty$. Fix $k>K$.
	If $a>b_k$, every $U_{k,b}$ with $b\ge a$ reaches zero in
	finite time. Choose $D>a$ as in \eqref{start} by
	Lemma~\ref{largeinitial} or Proposition~\ref{fasth}, taking
	$C_0=a^{1-1/p}\sup_M|\nabla\log u|$.
	Choose $o_j$ so that $u(o_j)\to a$. On $B_j(o_j)$ take
	$u_j=u$, $f_j=f$ and $K_j=K$. Proposition~\ref{exclude}
	shows that $U_{k,a}$ cannot have a finite zero, a contradiction.
	Finally, $\sup_M u\le\limsup_{k\downarrow K} b_k\le b_K$ by
	Lemma~\ref{bmax}.
\end{proof}

\begin{remark}\label{ratefree}
	At $\lambda=\lambda_K$ the rate in Theorem~\ref{main} ensures
	existence of the model. If a positive entire solution is given, the
	comparison and rigidity require no rate. Indeed for $k>K$ one has
	$\lambda<\lambda_k$. The proof above gives $0<\sup_M u\le b_k$,
	independently of the construction at $K$. The $b_k$ remain bounded
	as $k\downarrow K$ by Lemma~\ref{largeinitial} or
	Proposition~\ref{fasth}. Every limit point is positive and admissible
	at $K$ by persistence of finite zeros. Thus the admissible set has a
	largest element and $\limsup_{k\downarrow K}b_k\le b_K$. The proofs
	below use just these two properties.
\end{remark}

\begin{proposition}\label{distance}
	Under the assumptions of Theorem~\ref{main}, $v=U^{-1}(u)$
	satisfies \eqref{twopoint}, and \eqref{sharp} holds on $M$.
\end{proposition}

\begin{proof}
	Fix $k>K$ and $b>b_k$. By Proposition~\ref{heightbound},
	$u\le b_k<b$. Every profile of initial value greater than
	$b_k$ reaches zero. Apply Lemma~\ref{continuation} to the
	restrictions of $u$ to $B_j(o)$ for a fixed $o$, with $a=b_k$
	and $D>b$ sufficiently large. The supremum in \eqref{Q} is now
	the supremum over $M$. Hence
	\begin{equation}\label{strictglobal}
		\sup_M|\nabla U_{k,b}^{-1}(u)|^2<1 .
	\end{equation}
	Integrating along a minimizing geodesic from $x$ to $y$ gives
	\[
		|U_{k,b}^{-1}(u(x))-U_{k,b}^{-1}(u(y))|\le d_g(x,y).
	\]
	For fixed $b>b_K$ we have $b>b_k$ for all $k>K$ close to $K$.
	Letting $k\downarrow K$ gives the same inequality for $U_{K,b}$.
	Next let $b\downarrow b_K$. For $0<s<b_K$ the inverse converges
	by Lemma~\ref{ode}. At $s=b_K$, for every $\epsilon>0$ we have
	$U_{K,b}(\epsilon)<b_K$ once $b$ is close enough to $b_K$.
	Thus $0\le U_{K,b}^{-1}(b_K)<\epsilon$ and the limit is zero.
	This proves \eqref{twopoint} even at the upper endpoint.

	Where $u<b_K$, $v$ is $C^1$ and $|\nabla v|\le1$. Consequently
	\[
		|\nabla u(x)|=-U'(v(x))|\nabla v(x)|\le F(u(x)).
	\]
	At $u(x)=b_K$, the point $x$ is a maximum and $U'(0)=0$.
	The existence and uniqueness of the radius follow from
	Lemmas~\ref{ode} and~\ref{bmax}.
\end{proof}

\subsection{Equality at one point}

\begin{lemma}\label{polecontact}
	If equality holds at one point in either inequality in
	\eqref{sharp}, then $|\nabla v|=1$ at some regular point of $u$.
\end{lemma}

\begin{proof}
	If $u(x)<b_K$ and the gradient bound is an equality at $x$,
	then $|\nabla u(x)|=F(u(x))>0$ and $|\nabla v(x)|=1$.
	It remains to treat $u(o)=b_K$. By Proposition~\ref{distance},
	$v(x)\le d_g(o,x)$, so $u(x)\ge U(d_g(o,x))$. The manifold is
	noncompact by \eqref{equation} and $f>0$. For each $R>0$ we
	may apply Lemma~\ref{ball} to obtain
	\[
		b_K-U(R)\ge b_K-\min_{\partial B_R(o)}u
		\ge I_K(f(U),R)=b_K-U(R).
	\]
	Take a minimizing geodesic $\gamma$ from $o$ to a boundary point
	where $u=U(R)$. Since $v=U^{-1}(u)$ is $1$-Lipschitz and
	$v(\gamma(0))=0$ and $v(\gamma(R))=R$, the two endpoint
	inequalities give
	\[
		R-(R-t)\le v(\gamma(t))\le t .
	\]
	Thus $v(\gamma(t))=t$ and $u(\gamma(t))=U(t)$.
	For $0<t<R$, differentiation gives
	\[
		0<|U'(t)|=|\ip{\nabla u,\dot\gamma}|
		\le|\nabla u|\le |U'(t)|.
	\]
	Every interior point is a regular equality point.
\end{proof}

\begin{lemma}\label{propagate}
	Let $\mathcal O$ be a component of $\{|\nabla u|>0\}$.
	If $|\nabla v|=1$ somewhere on $\mathcal O$, then
	\begin{equation}\label{hess}
		|\nabla v|=1,\qquad
		\nabla\nabla v=K\coth(Kv)(g-\dd v\otimes\dd v)
		\quad\text{on }\mathcal O.
	\end{equation}
	Moreover $\Ric(\nabla v,\nabla v)=-(n-1)K^2$ on $\mathcal O$.
\end{lemma}

\begin{proof}
	Set $w=|\nabla v|^2$. At any point of $\mathcal O$ with
	$w=1$, choose a neighborhood where $1/2<w\le1$ and $v$ is
	bounded away from zero. Lemma~\ref{nearcontact} with $k=K$ gives
	\[
		\mathcal L_p(1-w)\le C(1-w)+C|\nabla(1-w)|.
	\]
	The matrix $w^{p/2-1}A$ is uniformly elliptic on this
	neighborhood. Writing $|\nabla(1-w)|$ as the scalar product of
	$\nabla(1-w)$ with its unit direction, taken to be zero where
	the gradient vanishes, gives a bounded drift. On a smaller
	relatively compact neighborhood the first derivatives of
	$w^{p/2-1}A$ are bounded, so the same holds after expansion
	in nondivergence form. The strong
	minimum principle \cite[Theorem~3.5]{GT} applied to $1-w\ge0$
	yields $w=1$ nearby. Thus $\{w=1\}$ is open and closed in
	$\mathcal O$, and $w\equiv1$ there.

	Now $v_{1i}=0$ since $w_i=2w^{1/2}v_{1i}=0$. Taking
	$h=(n-1)K\coth(Kv)$ in \eqref{contact}, we obtain
	\[
		0=\sum_{i,j=2}^n
		\big(v_{ij}-K\coth(Kv)\delta_{ij}\big)^2
		+\Ric(\nabla v,\nabla v)+(n-1)K^2.
	\]
	Both terms are nonnegative, which proves the assertions.
\end{proof}

\begin{proposition}\label{polegeometry}
	Under the assumptions of Theorem~\ref{main}, if \eqref{hess}
	holds on a nonempty component $\mathcal O$ of the regular set,
	then \eqref{rigid} holds.
\end{proposition}

\begin{proof}
	By \eqref{hess}, $\nabla_{\nabla v}\nabla v=0$ and
	$\dd v(\nabla v)=1$.
	The integral curves of $\nabla v$ are unit speed geodesics,
	parametrized by $t=v$. They exist for $0<t<\infty$. Indeed, at
	a finite endpoint $t_*>0$ completeness gives a limit point
	with $u=U(t_*)$ and $|\nabla u|=|U'(t_*)|>0$, so the curve extends
	in $\mathcal O$. Flowing from a level $\Sigma=\{v=t_1\}\cap\mathcal O$
	identifies $\mathcal O$ with $(0,\infty)\times\Sigma$, and
	$\Sigma$ is connected. For tangent vectors transported by the
	flow, $[\partial_t,X]=[\partial_t,Y]=0$. Hence
	\begin{align*}
		\partial_t g_t(X,Y)
		&=\ip{\nabla_X\nabla v,Y}+\ip{X,\nabla_Y\nabla v}\\
		&=2\nabla\nabla v(X,Y)=2K\coth(Kt)g_t(X,Y),\\
		\partial_t\big(S_K(t)^{-2}g_t\big)&=0 .
	\end{align*}
	In particular $g=\dd t^2+S_K(t)^2g_{t_1}/S_K(t_1)^2$ on
	$\mathcal O$. Each flow line has a limit as $t\downarrow0$
	by completeness. A path in $\Sigma$ of length $l$ has length
	$lS_K(t)/S_K(t_1)$ after transport to the level $t$. Thus all
	the limits are a single point $o$. We have $v(o)=0$ and
	\[
		v(x)=|v(x)-v(o)|\le d_g(o,x)
		\le\int_0^{v(x)}|\nabla v|\,\dd t=v(x),\qquad x\in\mathcal O.
	\]
	Any limit point $x\ne o$ of $\mathcal O$ therefore satisfies
	$v(x)=d_g(o,x)>0$ and $|\nabla u(x)|=F(u(x))>0$. A small
	connected neighborhood in the regular set meets $\mathcal O$,
	so $x\in\mathcal O$. Since $n\ge2$, $M\setminus\{o\}$ is
	connected and $\mathcal O=M\setminus\{o\}$.

	For small $t$ the levels are the full geodesic spheres centered
	at $o$. In geodesic polar coordinates, which agree with the
	flow coordinates, $t^{-2}g_t\to g_{\mathbb S^{n-1}}$. Since
	$S_K(t)/t\to1$ and $S_K(t)^{-2}g_t$ is independent of $t$,
	\[
		g=\dd t^2+S_K(t)^2g_{\mathbb S^{n-1}},\qquad u=U(t).
	\]
\end{proof}

\begin{proof}[Proof of Theorem~\ref{main}]
	Lemma~\ref{bmax} gives \eqref{model} and Propositions~\ref{heightbound}
	and~\ref{distance} give both inequalities. If one of them is
	an equality at a point, Lemmas~\ref{polecontact} and~\ref{propagate}
	yield \eqref{hess}. Proposition~\ref{polegeometry} gives \eqref{rigid}.
	Conversely, \eqref{flux} and \eqref{pole} show that this radial
	function is $C^1$ and the flux through $\partial B_t(o)$ is
	$O(t^n)$ at zero. It solves \eqref{equation} weakly across $o$
	and realizes equality at every height.
\end{proof}

\begin{corollary}[Comparison below a prescribed height]\label{boundedbranch}
	Let $1<p<n$, $K>0$ and assume \eqref{Ric}. Let $f>0$ be $C^2$
	on $(0,\infty)$, $H(0+)=0$, and suppose for some $0<B<B'$ that
	\[
		0\le sH'(s)\le\beta H(s)\quad(0<s<B'),\qquad 0<\beta<p^*-p .
	\]
	If $C(n,p,\beta)K<H(B)^{1/p}$, the conclusions of
	Theorem~\ref{main} hold among positive solutions $u\le B$ with
	\[
		b_K\ \text{replaced by}\quad
		\max\{0<b\le B: U_{K,b}>0\ \text{on }[0,\infty)\}<B .
	\]
\end{corollary}

\begin{proof}
	Choose a smooth cutoff $0\le\chi\le1$ equal to one on $(0,B]$
	and zero near and above $B'$. Keep $\widehat H=H$ up to $B$ and
	extend by
	\[
		\frac{s\widehat H'(s)}{\widehat H(s)}
		=\chi(s)\frac{sH'(s)}{H(s)}+(1-\chi(s))\frac\beta2 .
	\]
	Then $\widehat H\to\infty$ and $\widehat f=s^{p-1}\widehat H$
	satisfies Theorems~\ref{local} and~\ref{main} with
	$\sigma=0$, $A_0=1$, $L=p-1+\beta$. Apply \eqref{localeq} on
	expanding balls to its extremal radial solution of height $\widehat b$.
	We get $\widehat H(\widehat b)^{1/p}\le C(n,p,\beta)K<H(B)^{1/p}$.
	Hence $\widehat b<B$. Every radial profile starting below or at $B$
	is unchanged until its first zero. Thus the indicated maximum and
	its profile are independent of the extension. Every $u\le B$ solves
	the extended equation, which proves the comparison and rigidity.
\end{proof}

\begin{remark}
	For $0<d<p^*-p$, take $H(s)=e^{s^d}-1$ or $H(s)=s^d+s^{p^*-p}$.
	In either case $sH'/H\to d$ at zero. Choose $d<\beta<p^*-p$,
	then $B'$ small and finally $K$ small for fixed $B<B'$.
\end{remark}

\subsection{The gradient as a function of the height}

The function $F^p$ has a finite, nonzero derivative
with respect to height at the upper endpoint. We record the
differential equation, which for $p=2$ gives the phase equation in
\cite[Lemma~3.3]{Sun}.

\begin{lemma}\label{phaselemma}
	Write $P(s)=F(s)^p$ with $s=U(r)$. Then
	$P\in C^1((0,b_K])$, $P(b_K)=0$ and
	\begin{equation}\label{pend}
		P'(b_K)=-\frac{p}{n(p-1)}f(b_K).
	\end{equation}
	On $0<s<b_K$ one has
	\begin{align}\label{phasep}
		&(n-1)P\left(\frac{p-1}pP''+f'\right)
		+(n-1)^2K^2 P^{2-2/p}\notag\\
		&\qquad=\left(\frac{p-1}pP'+f\right)
		\left(\frac{n(p-1)}pP'+f\right).
	\end{align}
\end{lemma}

\begin{proof}
	On $r>0$ we have $\dd s/\dd r=-|U'|$. Thus
	\begin{align}
		\frac{p-1}p P'(s)
		&=-\frac{p-1}{p|U'|}\frac{\dd}{\dd r}|U'|^p
		=-\frac{\dd}{\dd r}|U'|^{p-1}\notag\\
		&=(n-1)K\coth(Kr)|U'|^{p-1}-f(s).\label{firstphase}
	\end{align}
	By \eqref{pole} the product on the last line tends to
	$(n-1)f(b_K)/n$. The limit of $P'$ and continuity of $P$
	at $b_K$ give \eqref{pend}. Now differentiate with respect to $s$.
	Since $\dd r/\dd s=-P^{-1/p}$, we have
	\begin{align*}
		P\left(\frac{p-1}{p}P''+f'\right)
		&=(n-1)K^2(\coth^2(Kr)-1)P^{2-2/p}\\
		&\quad+\frac{p-1}p(n-1)K\coth(Kr)P^{1-1/p}P'.
	\end{align*}
	Replace $(n-1)K\coth(Kr)P^{1-1/p}$ by $(p-1)P'/p+f$
	and multiply by $n-1$ to get \eqref{phasep}.
\end{proof}

\begin{lemma}\label{fluxlower}
	For $r>0$,
	\begin{equation}\label{Bbound}
		\frac{f(U(r))}{|U'(r)|^{p-1}}
		\le\frac{S_K(r)^{n-1}}{\int_0^r S_K(t)^{n-1}\,\dd t}
		<\frac{nK}{\tanh(Kr)} .
	\end{equation}
\end{lemma}

\begin{proof}
	As $f$ is increasing and $U$ decreasing, \eqref{flux} gives
	\[
		S_K(r)^{n-1}|U'(r)|^{p-1}
		\ge f(U(r))\int_0^r S_K(t)^{n-1}\,\dd t .
	\]
	Also $S_K'=\cosh(Kr)$ and $S_K''=K^2 S_K$. Hence
	\[
		\left(\frac{S_K^n}{n S_K'}\right)'
		=S_K^{n-1}-\frac{K^2 S_K^{n+1}}{n(S_K')^2}<S_K^{n-1}.
	\]
	Integration from $0$ to $r$ yields the second inequality.
\end{proof}

\begin{proof}[Proof of Corollary~\ref{integralgrad}]
	By the radial equation and Lemma~\ref{fluxlower},
	\begin{align*}
		\frac{\dd}{\dd r}|U'|^{p-1}
		&=f(U)-(n-1)K\coth(Kr)|U'|^{p-1}\\
		&<f(U)-\frac{n-1}{n}f(U)=\frac1n f(U)\qquad(r>0).
	\end{align*}
	Multiplication by $|U'|$ and integration give
	\[
		\frac{p-1}p|U'(r)|^p
		<\frac1n\int_0^r f(U(t))|U'(t)|\,\dd t
		=\frac1n\int_{U(r)}^{b_K}f(s)\,\dd s .
	\]
	Apply Theorem~\ref{main} at $U(r)=u(x)$. The inequality is
	strict for $r>0$ and is an equality exactly at $u(x)=b_K$.
	The rigidity follows from Theorem~\ref{main}. Finally,
	\eqref{pend} and $f(b_K)>0$ give
	\[
		\lim_{r\downarrow0}
		\frac{|U'(r)|^p}{\int_{U(r)}^{b_K} f(s)\,\dd s}
		=\frac{p}{n(p-1)} .
	\]
	Thus even on the model the coefficient cannot be decreased.
\end{proof}

\begin{corollary}\label{monotonek}
	Let $k>K>0$ and suppose $f$ satisfies Theorem~\ref{main} at $K$.
	Then $b_K<b_k$ and, if $U_{K,b_K}(r)=U_{k,b_k}(t)>0$,
	\[
		|U_{K,b_K}'(r)|<|U_{k,b_k}'(t)|.
	\]
	For $f(s)=s^{p-1+d}$, $0<d<p^*-p$, the function
	$r\mapsto |U'(r)|/U(r)^{1+d/p}$ is strictly increasing.
\end{corollary}

\begin{proof}
	The radial solution on $\mathbb H^n_{-K^2}$ satisfies the
	assumptions of Theorem~\ref{main} with parameter $k$.
	Equality in either comparison would force curvature $-k^2$.
	For the power source, write $\sigma=k/K>1$. Direct substitution
	in \eqref{radial}, followed by the inverse scaling, gives
	\[
		b_k=\sigma^{p/d}b_K,\qquad U_{k,b_k}(t)=\sigma^{p/d}U(\sigma t).
	\]
	For $0\le r_1<r_2$ choose $\sigma^{p/d}=U(r_1)/U(r_2)$
	and $t=r_2/\sigma$. The comparison just proved yields
	$|U'(r_1)|<\sigma^{1+p/d}|U'(r_2)|$, as required.
\end{proof}

\subsection{The sharp constant for the logarithmic gradient}
\begin{proposition}\label{limits}
	Let $\alpha_+$ be the largest nonnegative root of
	\[
		\lambda+(p-1)\alpha^p-(n-1)K\alpha^{p-1}=0 .
	\]
	Under the assumptions of Theorem~\ref{main},
	\begin{equation}\label{asympt}
		\lim_{r\to\infty}\frac{|U'(r)|}{U(r)}=\alpha_+,\qquad
		\lim_{r\downarrow0}\frac{|U'(r)|^p}{b_K-U(r)}
		=\frac{p f(b_K)}{n(p-1)} .
	\end{equation}
	In particular the best constant for $|\nabla\log u|$ is
	$\sup_{r>0}|U'(r)|/U(r)$.
\end{proposition}

\begin{proof}
	The second limit follows from \eqref{pole}. For the first, let
	$z=|U'|/U$ and write $P(z)=\lambda+(p-1)z^p-(n-1)Kz^{p-1}$.
	By Lemma~\ref{ode}, $H(U)\to\lambda$. On each bounded interval
	of $z\ge0$ the right hand side of \eqref{riccati} converges
	uniformly to $P(z)$. For any $\eta>0$ and all large $t$ it is
	positive and bounded away from zero on
	$[\alpha_++\eta,L_1]$ for large $L_1$, and at least
	$(p-1)z^p/2$ on $[L_1,\infty)$. Reaching $\alpha_++\eta$ or
	higher at such a time would force $z'\ge z^2/2$ after a finite
	time, which is impossible. Thus $\limsup z\le\alpha_+$.

	For $\lambda<\lambda_K$ take $c$ strictly between the two
	nonnegative roots, so that $P(c)<0$. If $z(t_0)<c$ at a
	sufficiently late time, then
	$\sup_{0<s\le 2U(t_0)}H(s)+(p-1)c^p-(n-1)Kc^{p-1}<0$.
	Both strict inequalities persist at $t_0$ for a profile with
	initial value slightly larger than $b_K$. As its height decreases
	and $m\ge(n-1)K$, the constant $c$ remains an upper barrier for
	its logarithmic slope. The profile stays positive for all time,
	contradicting maximality of $b_K$. Let $c\uparrow\alpha_+$.
	For $\lambda=\lambda_K$, $P$ is strictly positive on
	$[0,\alpha_+-\eta]$, so \eqref{riccati} forces $z$ above this
	interval and prevents a return. This proves the first limit.
	The last assertion follows by evaluating \eqref{sharp} on the
	solution in \eqref{rigid}.
\end{proof}

\begin{proof}[Proof of Theorem~\ref{power}]
	Write $z=-U'/U$, $m=(n-1)K\coth(Kt)$. Here $H(U)=U^d$,
	$\alpha_+=L$ and $z(0)=0$. At an interior
	local maximum of $z$ we obtain from \eqref{riccati}
	\begin{align*}
		m z^{p-1}&=H(U)+(p-1)z^p,\\
		0\ge (z^{p-1})''&=-dH(U)z-m'z^{p-1},\\
		m'&=(n-1)K^2-m^2/(n-1).
	\end{align*}
	Multiplying the second inequality by $(n-1)z^{p-1}$ and using
	the other two identities gives
	\begin{align}\label{threshold}
		&(p-1)^2z^{2p}
		+\big(2(p-1)-(n-1)d\big)H(U)z^p+H(U)^2\notag\\
		&\hspace{40mm}\le(n-1)^2K^2z^{2p-2}.
	\end{align}
	If $d\le d_c$, every local maximum is strictly smaller than $L$.
	Since $z\to L$, a value $z\ge L$ at a finite point would give
	a local maximum at least $L$. Thus $z<L$ everywhere.

	If $d>d_c$, then $dL>2K$. As $z\to L$, integration gives
	$U^d=o(e^{-2Kt})$. On the other hand,
	\[
		m-(n-1)K=\frac{2(n-1)K}{e^{2Kt}-1}.
	\]
	For all sufficiently large $t$ with $L/2\le z\le L$ we have
	\[
		(z^{p-1})'=U^d+(p-1)z^{p-1}(z-L)
		-\frac{2(n-1)K}{e^{2Kt}-1}z^{p-1}<0 .
	\]
	If $z$ fell to or below $L$ at such a late time, it could
	never converge to $L$, since eventually $z>L/2$. Thus $z>L$
	for large $t$. It follows that $\max z>L$ is attained at finite
	distance.

	We next determine all stationary points. Put $m_0=(n-1)K$.
	Differentiating \eqref{riccati} and eliminating $U^d$ gives
	\begin{align}
		z''&=((p-d)z-m)z'-(p-2)\frac{(z')^2}{z}
		-\frac{z}{p-1}Q(m,z),\label{zsecond}\\
		Q(m,z)&=\frac{m_0^2-m^2}{n-1}+dz(m-(p-1)z).\notag
	\end{align}
	At $z'=0$ we have $z''=-zQ/(p-1)$. If also $Q=0$, then
	\[
		z'''=-\frac{zm'}{p-1}Q_m,\qquad
		Q_m=dz-\frac{2m}{n-1},\qquad Q_z=d(m-2(p-1)z).
	\]
	If $Q_m=0$ as well, another differentiation gives
	$z^{(4)}=2z(m')^2/((n-1)(p-1))>0$ since $Q_{mm}=-2/(n-1)$.
	All these differentiations are legitimate for $t>0$, where
	$U,z>0$. Thus every local maximum is nondegenerate and has $Q>0$.

	At stationary points \eqref{riccati} gives
	\[
		x=\frac{(p-1)z}{m}
		=\left(1+\frac{U^d}{(p-1)z^p}\right)^{-1}\in(0,1),\qquad
		\frac Q{m^2}=\frac{m_0^2/m^2-1}{n-1}+\frac{d}{p-1}x(1-x).
	\]
	By Corollary~\ref{monotonek}, $z/U^{d/p}$ is strictly increasing.
	Hence the values of $x$ at successive stationary points strictly
	increase. Suppose a local maximum at $a$ precedes a stationary
	point $b$ with $Q(b)\le0$, writing $Q(b)=Q(m(b),z(b))$.
	Then $x(b)>1/2$, for otherwise both terms in $Q/m^2$ increase
	from $a$ to $b$. In particular $Q_z(b)<0$.

	We use two consequences at a point $b$ with $Q(b)\le0$, $Q_z(b)<0$.
	\begin{enumerate}[label=\rmfamily(\alph*)]
		\item If $Q_m(b)\le0$, then $dz(b)\le2m(b)/(n-1)$ and
		$2(p-1)z(b)>m(b)$, so $d<4(p-1)/(n-1)$. Since
		$\det D^2 Q=d(4(p-1)/(n-1)-d)>0$ and $Q_{mm}<0$, concavity gives
		\[
			Q(a)\le Q(b)+Q_m(b)(m(a)-m(b))+Q_z(b)(z(a)-z(b))<0
		\]
		for every $a<b$ with $z(a)>z(b)$. No such $a$ is a local maximum.
		\item If $Q_m(b)>0$, then $Q_m>0$ and $Q_z<0$ throughout
		$m\le m(b)$, $z\ge z(b)$. Hence $Q(c)<0$ for $c>b$ with
		$z(c)>z(b)$, excluding a later higher maximum.
	\end{enumerate}
	Between two local maxima the minimum would occur at an interior
	point $b$ strictly below both. Since $Q(b)\le0$, one of
	\textup{(a)}, \textup{(b)} gives a contradiction. For $d\le d_c$,
	$Q_m<0$ at every stationary point since $(p-1)z<m$. Any local
	maximum would be followed by a lower minimum as $z<L$ and $z\to L$,
	contrary to \textup{(a)}. For $d>d_c$ the unique maximum is at
	some $r_d>0$. Since $z(0)=0$ and $z$ approaches $L$ from above,
	any decrease before $r_d$ or increase after $r_d$ would give
	a second local maximum. There are no constant intervals.

	At a stationary point $b$ inside a monotone interval we would have
	$z''=Q=0$ and $Q_m\ne0$, since $z^{(4)}>0$ when $Q_m=0$.
	Hence $z'''$ has the sign of $Q_m$. On a decreasing interval
	this sign is negative, contradicting \textup{(a)} with the preceding
	maximum. On an increasing interval $Q_m>0$ forces $d>d_c$ and
	\[
		m-(p-1)z=\frac{m^2-m_0^2}{(n-1)dz}<m/2 .
	\]
	Thus $Q_z<0$, contradicting \textup{(b)} with the later maximum.
	This proves the signs of $z'$. Theorem~\ref{main} gives
	$|\nabla\log u|\le z(U^{-1}(u))$ and the claimed equality cases.
	For $0<\delta_0=d/d_c-1<1$, complete the square in
	\eqref{threshold}, now strict at $r_d$ since $z''(r_d)<0$. We get
	\[
		\big(H(U)-(p-1)\delta_0 C_d^p\big)^2
		+(p-1)^2(1-\delta_0^2) C_d^{2p}
		<(n-1)^2K^2 C_d^{2p-2},
	\]
	which proves \eqref{improved}.

	\emph{Behavior as $d\downarrow d_c$.}
	Write $U_d$ for the extremal profile, $z_d=-U_d'/U_d$,
	$\epsilon=d-d_c$, $E=e^{-2Kr_d}$ and $\delta=C_d-L$.
	By \eqref{improved}, $\delta=O(\epsilon^2)$. The small initial
	value barrier in Lemma~\ref{bmax} and Theorem~\ref{local} give
	\[
		((n-1)K/p)^p\le U_d(0)^d\le C K^p
	\]
	uniformly near $d_c$ (fix $\beta>d_c$ below $p^*-p$).
	From any sequence $d\downarrow d_c$ extract a subsequence of
	converging initial values. By persistence of finite zeros the limit
	profile $U_*$ is positive everywhere, and $z_d\to z_*=-U_*'/U_*$
	locally uniformly. Part \textup{(i)} applied to $U_*$ gives
	$z_*<L$, so $r_d\to\infty$. Consequently $z_*$ is nondecreasing,
	with limit $l>0$. By \eqref{riccati},
	$(z_*^{p-1})'\to(p-1)l^{p-1}(l-L)$, necessarily zero. Thus $l=L$.

	For fixed large $T$, $s^{p-1}(m(T)-(p-1)s)$ is strictly decreasing
	on $[z_*(T),L]$, since $p z_*(T)>m(T)$. As $z_*'(T)\ge0$,
	\[
		U_*(T)^{d_c}\ge z_*(T)^{p-1}(m(T)-(p-1)z_*(T))
		>2(p-1)L^p e^{-2KT}.
	\]
	At the maximum \eqref{riccati} reads
	\begin{equation}\label{stationary}
		U_d(r_d)^d=(p-1)C_d^{p-1}\left(\frac{2LE}{1-E}-\delta\right).
	\end{equation}
	Using $z_d\le C_d$ from $T$ to $r_d$ gives
	\[
		(e^{C_dT}U_d(T))^d e^{-(dC_d-2K)r_d}
		\le E^{-1}U_d(r_d)^d
		\le\frac{2(p-1)LC_d^{p-1}}{1-E}.
	\]
	The limiting coefficient on the left strictly exceeds the limit
	on the right. Hence $(dC_d-2K)r_d\ge c>0$ and $r_d\ge c'/\epsilon$.
	On $[T,r_d]$, $z_d\ge c>0$ and \eqref{riccati} gives
	$L-z_d\le U_d^d/((p-1)z_d^{p-1})\le C e^{-c' t}$.
	Integration gives $U_d(r_d)\le C e^{-Lr_d}$. Since $Q(r_d)>0$,
	\[
		\frac{4(n-1)K^2 C_d^{p-2}}{d(1-E)^2}
		<E^{-1}U_d(r_d)^d\le C e^{-L\epsilon r_d}.
	\]
	This proves the other bound. Both estimates are uniform, since
	a sequence with $\epsilon r_d\to0$ or $\epsilon r_d\to\infty$
	would have a subsequence as above.

	Finally, \eqref{stationary} implies $\delta=O(E)$. For $s\ge0$,
	\[
		L\le z_d(r_d+s)\le C_d,\qquad
		e^{-C_ds}\le U_d(r_d+s)/U_d(r_d)\le e^{-Ls}.
	\]
	By \eqref{riccati},
	\[
		\big(U_d(z_d-L)\big)'=
		U_d\left(\frac{z_d^{2-p}U_d^d}{p-1}-\frac{2Lz_d}{e^{2Kt}-1}\right).
	\]
	Integrate from $r_d$ to infinity and divide by $U_d(r_d)$.
	Uniformly for $s\ge0$,
	$(e^{2K(r_d+s)}-1)^{-1}=Ee^{-2Ks}+O(E^2e^{-4Ks})$.
	Replacing $z_d$ by $L$ costs $O(E)$ in the coefficients, and
	$0\le e^{-Ls}-e^{-C_ds}\le\delta s e^{-Ls}$. Since
	$U_d(r_d)^d=O(E)$, integration of the two exponentials yields
	\begin{align*}
		\delta&=\frac{2L^2 E}{L+2K}
		-\frac{L^{1-p}U_d(r_d)^d}{(p-1)(1+d)}+O(E^2)\\
		&=\frac{2LE}{1+d_c}-\frac{2LE-\delta}{1+d}+O(E^2).
	\end{align*}
	Thus $\delta=2L\epsilon E/(d(1+d_c))+O(E^2)$.
	As $E=o(\epsilon)$, this proves \eqref{peaklimit}.
\end{proof}

\begin{remark}
	Let $L,d_c$ be as in Theorem~\ref{power}. For a general source
	in Theorem~\ref{main} with $\lambda=0$, the bound
	$|\nabla\log u|<L$ remains sharp whenever
	$sH'(s)/H(s)\le d_c$ everywhere. In \eqref{threshold} replace
	$d$ by $U H'(U)/H(U)$. A maximum strictly above $L$ is
	attained at finite distance if
	$\liminf_{s\downarrow0}sH'(s)/H(s)>d_c$, since then
	$H(s)\le Cs^{d_1}$ near zero for some $d_1>d_c$.
\end{remark}

\begin{remark}[Pointwise equality and the supremum]\label{counter}
	Even the supremum of the quotient in the gradient comparison
	can be one on a manifold which is not hyperbolic. Here is a
	family including $p=2$ and $p=4/3$. Take $n\ge3$, $m=n-1$,
	and assume $p/(p-1)$ is an even integer. Let
	\[
		X'=(p-1)K(1-X^{p/(p-1)}),\quad X(0)=0,\qquad
		a(t)=(1-X(t)^{p/(p-1)})^{-1/p}.
	\]
	Separation of variables gives a smooth increasing solution on
	$\mathbb R$ with limits $\pm1$ at $\pm\infty$. Differentiation
	gives
	\[
		\frac{a'}a=K X^{1/(p-1)},\qquad
		\frac{a''}a=K^2X^{p/(p-1)-2}.
	\]
	On $\mathbb R\times\mathbb T^m$ take $g=\dd t^2+a(t)^2g_{\mathbb T^m}$
	with a flat torus. Since $a\ge1$ this metric is complete.
	The radial and tangential sectional curvatures are $-a''/a$
	and $-(a'/a)^2$, respectively. Both are at least $-K^2$,
	and the tangential curvature vanishes at $t=0$.

	Set $d=p(p-1)/m$, $L=mK/(p-1)$ and
	$u=C a^{-m/(p-1)}$, $C^d=(p-1)K L^{p-1}$. Then $d\le d_c$,
	\[
		\frac{u'}u=-L X^{1/(p-1)},\qquad
		a^m|u'|^{p-2}u'=-C^{p-1}L^{p-1}X.
	\]
	The latter identity also holds at $t=0$ by continuity. Thus
	\[
		-\Delta_pu=-a^{-m}(a^m|u'|^{p-2}u')'
		=L^{p-1}X'u^{p-1}=u^{p-1+d}.
	\]
	Since $|\nabla\log u|=L|X|^{1/(p-1)}<L$ and $u\to0$ at both
	ends, Proposition~\ref{limits} and Theorem~\ref{main} give
	\[
		\sup_M|\nabla\log u|=L,\qquad
		\sup_M\frac{|\nabla u|}{F(u)}=1.
	\]
	In fact $u<b_K$ everywhere by rigidity, and neither supremum
	is attained. For $p=2$, $a(t)=\cosh(Kt)$ and the source is the
	one in \eqref{introexample}.
\end{remark}

\subsection{The critical equation under nonnegative Ricci curvature}
\begin{lemma}\label{radcrit}
	Suppose $1<p<n$ and $f$ satisfies Lemma~\ref{ode}, with
	$sf(s)\le p^*J(s)$ for $0<s\le b$. If $U_{0,b}>0$ on
	$[0,\infty)$, then $f(s)=c s^{p^*-1}$ on $(0,b]$.
\end{lemma}

\begin{proof}
	Write $V=U_{0,b}$ and $\alpha=(n-p)/p$. The flux estimates in
	Lemma~\ref{cross} give $r|V'|\le CV$, $r^pH(V)\le C$.
	As $J(s)/s^{p^*}$ is nonincreasing, it has a limit
	$L\in(0,\infty]$ at zero. Put
	\[
		t=\log r,\qquad X=r^\alpha V,\qquad Y=r^{n/p}(-V').
	\]
	Then $Y\le CX$ and
	\[
		X^{p^*-p}\frac{J(V)}{V^{p^*}}=r^p\frac{J(V)}{V^p}\le C.
	\]
	Thus $X,Y$ are bounded and, by \eqref{poho},
	\[
		0\le P(r)=\frac{p-1}pY^p+r^nJ(V)-\alpha XY^{p-1}\le CX^p,
		\qquad P'\ge0 .
	\]
	If $L=\infty$ then $X\to0$, hence $P\equiv0$.

	Suppose $L<\infty$. For $0<\delta<1$ we have
	\[
		\frac{J(s)-J((1-\delta)s)}{\delta s}
		\le f(s)\le\frac{J((1+\delta)s)-J(s)}{\delta s}.
	\]
	Divide by $s^{p^*-1}$, let $s\downarrow0$ and then
	$\delta\downarrow0$ to obtain $f(s)/s^{p^*-1}\to p^* L$.
	Denoting differentiation in $t$ by a dot, we find
	\begin{align*}
		\dot X&=\alpha X-Y,\qquad
		(Y^{p-1})^{\displaystyle\cdot}
		=r^{n-\alpha}f(V)-\alpha Y^{p-1}
		=(p^*L+o(1))X^{p^*-1}-\alpha Y^{p-1},\\
		P&=\frac{p-1}pY^p+(L+o(1))X^{p^*}-\alpha XY^{p-1}.
	\end{align*}
	If $\lim P>0$, then $X$ stays away from zero. At any late zero
	of $\dot X$, we have $Y=\alpha X$ and
	\[
		X(Y^{p-1})^{\displaystyle\cdot}
		=p^*P+(p^*/p-1)(\alpha X)^p+o(1)>0 .
	\]
	Here we used $P=(L+o(1))X^{p^*}-(\alpha X)^p/p$ at $\dot X=0$.
	Hence $\dot Y>0$ and $\ddot X<0$ at each such point.
	Consequently $X$ is eventually monotone and converges to some
	$l>0$. Boundedness of the derivative of $Y^{p-1}$ implies
	uniform continuity of $Y$ and hence of $\dot X$. Thus $\dot X\to0$
	and $Y\to\alpha l$. The equation for $Y^{p-1}$ now gives
	$p^* L l^{p^*-p}=\alpha^p$, whence
	$\lim P=(\alpha l)^p(1/p^*-1/p)<0$. This contradiction gives
	$P\equiv0$ in both cases. Since $V$ takes every value in $(0,b]$,
	\eqref{poho} yields $(J(s)/s^{p^*})'=0$ there.
\end{proof}

\begin{proof}[Proof of Theorem~\ref{critical}]
	Write $g(s)=f(a)(s/a)^q$, $p-1<q<p^*-1$. Let $\widehat f=f$
	on $(0,a]$ and $\widehat f=g$ above $a$. In this proof the profiles
	are for $\widehat f$, which is locally Lipschitz away from zero.
	For $\widehat J(s)=\int_0^s\widehat f$ we have $p^*\widehat J\ge s\widehat f$,
	since $(p^*\widehat J-s\widehat f)'=(p^*-1-q)g>0$ for $s>a$.
	Lemma~\ref{radcrit} shows that every $U_{0,b}$ with $b>a$
	reaches zero in finite time. Also \eqref{shifted} on expanding
	balls gives $|\nabla u|\le C_0u^{1/p}$, $C_0=C(n,p)f(a)^{1/p}$.

	Suppose $U_{0,a}$ also reaches zero. Since the extended source is
	a power at infinity, the dilation argument of
	Lemma~\ref{largeinitial} gives $D>a$ with speed greater than
	$2C_0 a^{1/p}$ on $[0,a]$. Indeed the normalized sources converge
	to $s^q$ uniformly on compact intervals including zero by
	monotonicity, with uniform local Lipschitz bounds away from zero.
	By compactness of $[a,D]$ all the zeros persist for some fixed
	$k>0$ and \eqref{start} holds. To approximate the corner while
	preserving the equation, take a smooth $0\le\chi\le1$ equal to
	zero on $(-\infty,0]$ and one on $[1,\infty)$, and put
	\[
		f_j(s)=f(s)+\int_a^s\chi(j(t-a))\big(g'(t)-f'(t)\big)\,\dd t .
	\]
	Then $f_j=f$ on $(0,a]$, $f_j'$ is a convex combination of
	$f'$ and $g'$, and $\sup|f_j-\widehat f|\le C/j$ for large $j$.
	Thus $u$ solves the equation with each $C^2$ source $f_j$.
	Choose $u(o_j)\to a$ and apply Proposition~\ref{exclude} on
	$B_j(o_j)$ with $K=0$. Its limiting source is $\widehat f$,
	so $U_{k,a}$ cannot have a finite zero, a contradiction.
	Now $U_{0,a}$ stays positive, and Lemma~\ref{radcrit} gives
	$f(s)=cs^{p^*-1}$ on $(0,a]$.

	Apply \cite{HSWcrit} to $c^{1/(p^*-p)}u$ (a closed manifold is
	excluded by integration). In Euclidean coordinates centered at the
	maximum one obtains, with $p'=p/(p-1)$,
	\begin{equation}\label{bubble}
		u=a(1+d r^{p'})^{-\alpha},\qquad
		\alpha=\frac{n-p}p,\qquad
		d=\frac{(c/n)^{1/(p-1)}}{\alpha p'}a^{(p^*-p)/(p-1)}.
	\end{equation}
	Since $|\nabla u|/u=\alpha p'd r^{p'-1}/(1+d r^{p'})$ and
	$d r^{p'}=(a/u)^{1/\alpha}-1$, raising to the power $p$ gives
	\eqref{criticalF}.
\end{proof}

\section{Conformal comparison of the intermediate Schouten curvature}
\label{geometry}

\subsection{The normal curvature under a change of metric}
We return to \eqref{notation} and put
\[
	h(t)=(n-1)K\coth(Kt),\qquad B(t)=\frac{f(U(t))}{|U'(t)|^{p-1}},
	\qquad \omega(t)=\log\rho(t).
\]
The one-variable functions below are evaluated at $t=v$ unless an
argument is specified. Calculations of curvature are confined to
$\mathcal N$. The length metrics in the statements only require
continuous positive conformal factors.

For $\widetilde g=e^{2\omega}g$ the conformal change formulas give
\begin{align*}
	\Ric_{\widetilde g}
	&=\Ric_g-(n-2)(\nabla\nabla\omega-\dd\omega\otimes\dd\omega)
	-\big(\Delta\omega+(n-2)|\nabla\omega|^2\big)g,\\
	e^{2\omega}R_{\widetilde g}
	&=R_g-2(n-1)\Delta\omega-(n-1)(n-2)|\nabla\omega|^2 .
\end{align*}
By \eqref{Ap},
\begin{align}\label{conformal}
	A_{\widetilde g}^{(p)}-A_g^{(p)}
	&=-(p-2)\nabla\nabla\omega-\Delta\omega\,g
	+(p-2)\dd\omega\otimes\dd\omega
	-\frac{n+p-4}2|\nabla\omega|^2g .
\end{align}
Taking $e_1=\nu$ and differentiating the composition gives
\begin{align*}
	\omega_{11}&=\omega''w+\omega'v_{11},&
	\Delta\omega&=\omega''w+\omega'\Delta v,\\
	\omega_1^2&=(\omega')^2 w,&
	\Delta v+(p-2)v_{11}&=w^{1-p/2}\Delta_pv.
\end{align*}
Combining these formulas with \eqref{inverse} gives
\begin{equation}\label{normal}
	\begin{aligned}
		&\rho^2 A_{\widetilde g}^{(p)}(\widetilde\nu,\widetilde\nu)
		-A_g^{(p)}(\nu,\nu)\\
		&\quad=-(p-1)\omega''w-\omega'w^{1-\frac p2}\Delta_pv
		-\frac{n-p}2(\omega')^2w\\
		&\quad=-\left((p-1)\omega''+h\omega'
		+\frac{n-p}2(\omega')^2\right)w
		-\omega' B(w^{1-\frac p2}-w).
	\end{aligned}
\end{equation}
The first term is determined by the radial change on the model.
The remaining term is zero precisely at $w=1$ if $\omega'\ne0$.

For later use put $E=\Ric_g+(n-1)K^2g$. Then $E\ge0$ and
\begin{equation}\label{E}
	A_g^{(p)}(\nu,\nu)+c_p K^2
	=\frac1{n-2}\left((p-2)E(\nu,\nu)+
	\frac{n-p}{2(n-1)}\tr_g E\right).
\end{equation}
For $2\le p\le n$ both coefficients are nonnegative. For $p<2$,
use $\tr_g E\ge E(\nu,\nu)$ and
\[
	p-2+\frac{n-p}{2(n-1)}
	=\frac{(2n-3)p-(3n-4)}{2(n-1)}.
\]
This explains the lower endpoint in \eqref{absolute}.

\subsection{Completeness and the normal curvature bound}
\begin{proof}[Proof of Theorem~\ref{green}]
	Clearly \textup{(i)} implies \textup{(ii)}. On the punctured model
	$v=r$, $w=1$. Each end must have infinite radial length, and
	\eqref{normal} gives exactly the differential inequality in
	\eqref{ricomega}. This proves \textup{(iii)}.

	Conversely \eqref{ricomega} implies $\omega'<0$. Indeed, put
	$H_0=S_K^{(n-1)/(p-1)}$ and $\lambda_0=(n-p)/(2(p-1))$. Then
	\[
		(H_0 e^{\lambda_0\omega}\omega')'
		=\frac{H_0 e^{\lambda_0\omega}}{p-1}
		\left((p-1)\omega''+h\omega'+\frac{n-p}2(\omega')^2\right)\le0 .
	\]
	If $\omega'(t_0)\ge0$, then $\omega'\ge0$ on $(0,t_0)$, contrary
	to $\int_0^1\rho=\infty$. Since $0<w\le1$ on $\mathcal N$,
	\eqref{normal} gives \eqref{defect}, and \eqref{E} gives
	\eqref{absolute}. In either bound \eqref{normalorder} or
	\eqref{absolute} equality forces $w=1$, hence \eqref{rigid}.

	Let $P(s)=\int_1^s\rho(t)\,\dd t$. Theorem~\ref{main} gives
	\[
		|P(v(x))-P(v(y))|\le\operatorname{Length}_{\widetilde g}(\gamma)
	\]
	for any path $\gamma$ from $x$ to $y$ in $\Omega$.
	For a Cauchy sequence in this metric $P(v)$ stays bounded,
	also along connecting paths of length tending to zero.
	By \eqref{ricomega}, $v$ on these paths stays in a compact
	subinterval of $(0,\infty)$, where $\rho$ has a positive minimum.
	Thus the sequence is Cauchy for $g$ and its limit lies in $\Omega$.
	Local boundedness of $\rho(v)$ gives convergence for $\widetilde g$.

	On the model equality throughout is equivalent to
	$H_0e^{\lambda_0\omega}\omega'$ being constant. Since $G'=-1/H_0$,
	$e^{\lambda_0\omega}$ is affine in $G$ for $p\ne n$, and $\omega$
	is affine in $G$ for $p=n$. At infinity $G$ decays exponentially,
	so the intercept of $e^{\lambda_0\omega}$ for $p<n$ must be positive.
	For $p>n$ this affine function must vanish at the finite endpoint
	$G(0)$ to make $\int_0^1\rho$ diverge. In both cases \eqref{factor}
	gives $\rho(t)\sim C t^{-2}$ near zero by $S_K(t)\sim t$.
	For $p=n$, $G(t)=-\log t+C+o(1)$ there, so the length
	diverges precisely when $b\ge1$. All the listed factors tend to positive constants at
	infinity and satisfy \eqref{ricomega}.
\end{proof}

The Green function used above also gives a weak formula at points
where the normal direction is undefined.

\begin{proposition}\label{weakgreen}
	Under the assumptions of Theorem~\ref{green}, $G(v)$ satisfies
	on $\Omega$ the weak identity
	\begin{equation}\label{sourcegreen}
		-\Delta_p G(v)=
		\frac{f(u)}{S_K(v)^{n-1} F(u)^{p-1}}(1-w^{p/2})\ge0 .
	\end{equation}
	If $\Omega\ne M$, then on $M$ the flux of $G(v)$ has distributional
	negative divergence $|\mathbb S^{n-1}|\delta_o$.
\end{proposition}

\begin{proof}
	Let $\chi(s)=G(U^{-1}(s))$. For $s=U(t)$, $Y=|U'(t)|$ we have
	\[
		\chi'(s)=\frac{S_K(t)^{-(n-1)/(p-1)}}{Y},\qquad
		(p-1)\frac{\chi''(s)}{\chi'(s)}
		=\frac1Y\left(h+(p-1)\frac{Y'}Y\right)
		=\frac{f(s)}{|U'(t)|^p}.
	\]
	Testing \eqref{equation} with $(\chi'(u))^{p-1}\xi$ for
	$\xi\in C_c^\infty(\Omega)$ gives
	\begin{align*}
		-\Delta_p\chi(u)
		&=(\chi'(u))^{p-1}f(u)
		-(p-1)(\chi'(u))^{p-2}\chi''(u)|\nabla u|^p\\
		&=(\chi'(u))^{p-1}f(u)
		\left(1-\frac{|\nabla u|^p}{F(u)^p}\right).
	\end{align*}
	This proves \eqref{sourcegreen} across the critical set. In the
	remaining case \eqref{rigid} holds. The flux is
	$-S_K(t)^{1-n}\partial_t$, locally integrable at $o$, and its
	inward integral on each geodesic sphere is $|\mathbb S^{n-1}|$.
\end{proof}

\subsection{The radial family and comparison with space forms}
\begin{lemma}\label{allslopes}
	Assume the hypotheses of Theorem~\ref{main} and suppose
	$e(s)=sH'(s)/H(s)$ is positive and nonincreasing on $(0,\infty)$.
	The solution $U_{K,b}$ is positive on $[0,\infty)$ precisely for
	$0<b\le b_K$. At each fixed height $s\in(0,b_K)$ the gradient
	lengths realized by these profiles fill $[0,F(s)]$.
\end{lemma}

\begin{proof}
	Consider an initial value $b$ with finite first zero $R(b)$.
	Set $\beta=(n-1)/(p-1)$, $S=S_K$, $x=G(r)$, $x_0=G(R(b))$,
	$X=G(0)$ (possibly infinite), $V(x)=U_{K,b}(r)$ and $W(x)=S(r)^{p\beta}$.
	Primes on functions of $x$ denote $x$-derivatives. Since
	$\dd x/\dd r=-S^{-\beta}$,
	\[
		V'=S^\beta|U_{K,b}'|>0,\qquad
		-((V')^{p-1})'=Wf(V),\qquad V(x_0)=0,\quad V(X)=b .
	\]
	The function $h=-xW'/W=p\beta x S^{\beta-1}S_K'$ exceeds $p$
	and strictly increases with $x$. Indeed,
	\[
		\frac{S(r)^{1-\beta}}{x S_K'(r)}
		=\frac{\int_r^\infty S(t)^{-\beta}(\beta-\sech^2(Kt))\,\dd t}
		{\int_r^\infty S(t)^{-\beta}\,\dd t}.
	\]
	The identity follows by differentiation of $S^{1-\beta}/S_K'$,
	and the average is less than $\beta$ and increases strictly with $r$.
	Also $sf(s)/J(s)>p$ since $H$ increases. This ratio is
	nonincreasing since
	\[
		\frac{J(s)}{sf(s)}=\int_0^1\frac{f(ts)}{f(s)}\,\dd t,\qquad
		s\frac{\dd}{\dd s}\log\frac{f(ts)}{f(s)}=e(ts)-e(s)\ge0
		\quad(0<t<1).
	\]
	Put
	\[
		P=x\left(\frac{p-1}p(V')^p+WJ(V)\right)
		-\frac{p-1}p V(V')^{p-1}.
	\]
	Cancellation of the terms containing $V''$ gives
	\[
		P'=\left(1-h+\frac{p-1}p\frac{Vf(V)}{J(V)}\right)WJ(V).
	\]
	Here $P(x_0)>0$ and $P(X)=0$ by \eqref{pole}, since
	$(V')^{p-1}=O(r^n)$ and $x=O(1+|\log r|+r^{1-\beta})$ give
	$xW,xV'\to0$ at $r=0$.
	The coefficient in parentheses decreases, so $P>0$ on $(x_0,X)$.
	For $\xi=xV'/V$ we obtain
	\[
		\frac{x\xi'}{\xi}=1-\xi-\frac{xWf(V)}{(p-1)(V')^{p-1}}<0 .
	\]
	Indeed if $\xi<1$, positivity of $P$ bounds the last fraction
	from below by $Vf(V)(1-\xi)/(pJ(V))>1-\xi$.

	Let $\varphi=\partial_bV$, $A=(p-1)(V')^{p-2}$. The contraction
	in Lemma~\ref{ode} is $C^1$ in the initial value near the pole.
	In fact the integral for $Y^{p-1}$ divided by $r$ stays positive
	there, so its $1/(p-1)$ power has bounded derivative with respect
	to the trial function. Thus $\varphi(X)=1$ and differentiation
	of \eqref{flux} gives $A\varphi'=O(r^n)$ at the pole.
	At $x_0$ use $V$ as independent variable. The system
	\[
		\frac{\dd x}{\dd V}=\frac1{V'},\qquad
		\frac{\dd (V')^{p-1}}{\dd V}=-\frac{W(x)f(V)}{V'}
	\]
	is $C^1$ in its state variables up to $V=0$. Writing $x=x(s,b)$,
	$s=V$, gives $\varphi=-V'x_b$ and
	$\varphi'=-V''x_b-(V')^2x_{bs}$. Both have one-sided limits since
	$V''=-Wf(V)/A$ stays continuous there. With
	$\mathcal L\psi=(A\psi')'+Wf'(V)\psi$, differentiation gives
	\begin{align*}
		\mathcal L\varphi&=0,\quad \mathcal LV=e(V)Wf(V),\quad
		\mathcal L(xV'-aV)=(h-p-ae(V))Wf(V),\\
		\big[A(\varphi\psi'-\psi\varphi')\big]'&=\varphi\mathcal L\psi .
	\end{align*}
	Here $(A(xV')')'=-(pW+xW')f(V)-xWf'(V)V'$.
	Write $T_\psi=A(\varphi\psi'-\psi\varphi')$.
	For $\psi=V$ and $\psi=xV'-aV$ one has $T_\psi(X)=0$, since
	$A(xV')'=(p-1)(V')^{p-1}-xWf(V)\to0$ and $xV'\to0$.

	If $\varphi>0$ on $(x_0,X)$, then $T_V$ increases strictly
	from $T_V(x_0)\ge0$ to zero, a contradiction. Let $x_1$ be the
	last interior zero of $\varphi$. Then $\varphi'(x_1)>0$.
	Take $a=(h(x_1)-p)/e(V(x_1))>0$ and $\psi=xV'-aV$.
	As $h-p-ae(V)$ strictly increases through zero at $x_1$,
	$T_\psi'>0$ on $(x_1,X)$, so $T_\psi(x_1)<0$ and $\psi(x_1)>0$.
	Since $\xi$ decreases, $\psi>0$ on $[x_0,x_1]$.
	To the left of $x_1$, while $\varphi<0$, we have
	$T_\psi'>0$ and $T_\psi<T_\psi(x_1)<0$. A preceding zero,
	including $x_0$, would give $T_\psi=-A\psi\varphi'\ge0$ there.
	Thus $\varphi(x_0)<0$ and $\dd x_0/\dd b=-\varphi(x_0)/V'(x_0)>0$.

	Consequently $R'(b)<0$ on each component of the open set of
	initial values with a finite zero. A finite right endpoint is
	impossible, since the zero times would stay bounded and the
	limiting profile would also vanish by Lemma~\ref{ode}. This set
	is therefore $(b_K,\infty)$. Finally for $s\le b\le b_K$ the speed
	at height $s$ is continuous in $b$, also at $b=s$ by \eqref{pole}.
	It ranges from $0$ to $F(s)$ and cannot exceed $F(s)$ by
	Theorem~\ref{main}.
\end{proof}

\begin{proof}[Proof of Theorem~\ref{round}, part \rmfamily(i)]
	For $\rho=\sech(Kt)$ we have $\omega'=-K\tanh(Kt)$ and
	$\omega''=-K^2\rho^2$. Thus
	\begin{align*}
		(p-1)\omega''+h\omega'+\frac{n-p}2(\omega')^2
		&=K^2\left(-(p-1)\rho^2-(n-1)+\frac{n-p}2(1-\rho^2)\right)\\
		&=-c_p K^2(1+\rho^2).
	\end{align*}
	Substituting in \eqref{normal} gives
	\begin{align}\label{defectsphere}
		\rho^2\left(A_{\widetilde g}^{(p)}
		(\widetilde\nu,\widetilde\nu)-c_pK^2\right)
		&=A_g^{(p)}(\nu,\nu)+c_pK^2\notag\\
		&\quad+K\tanh(Kt)B(w^{1-p/2}-w)
		-c_p K^2(1+\rho^2)(1-w).
	\end{align}
	For the $a,b$ in part \textup{(i)}, write
	$D(y)=a(y^{1-p/2}-y)-b(1-y)$. By \eqref{E}, \eqref{defectsphere}
	gives \eqref{envelope}. Since
	\[
		D'(y)=b-a-\tfrac{p-2}2 a y^{-p/2},\qquad
		D''(y)=\tfrac{p(p-2)}4 a y^{-1-p/2}>0 ,
	\]
	the unique minimizer is
	\[
		y_*=\begin{cases}
			1,&pa\ge2b,\\
			\big((p-2)a/(2(b-a))\big)^{2/p},&pa<2b.
		\end{cases}
	\]
	Thus $D(y_*)=0$ in the first case and $D(y_*)<0$ in the second.
	In the first case equality in \eqref{sphere} forces $w=1$.
	By \eqref{pole}, $tB(t)\to n$ and $pa-2b\to(n-2)(p-2)K^2>0$
	as $t\downarrow0$. Under the extra hypothesis on $sH'/H$, Lemma~\ref{allslopes} realizes
	$w=y_*$ at each height on $\mathbb H^n_{-K^2}$, where $E=0$.
	This proves both optimality and necessity. Moreover
	$H(s)\le H(1)s^{e(1)}$ for $0<s<1$, so $\lambda=0$.
	By \eqref{asympt}, $B=H(U)(U/|U'|)^{p-1}\to0$ and $pa<2b$
	for large $t$.
	On the model use the new distance variable
	$\widetilde t=K^{-1}\arctan(\sinh(Kt))$. Then
	\[
		\dd\widetilde t=\rho\,\dd t,\qquad
		\rho S_K(t)=K^{-1}\sin(K\widetilde t),\qquad
		0\le \widetilde t<\frac{\pi}{2K}.
	\]
	This gives the open round hemisphere and proves the converse.
\end{proof}

\begin{proof}[Proof of Theorem~\ref{round}, part \rmfamily(ii)]
	Write $b=\cosh(KT)$, $C=\cosh(Kt)$ for $0<t<T$. We have
	\begin{align*}
		\rho^2&=\frac{b^2-1}{(b-C)^2},\qquad
		\omega'=\frac{K\sinh(Kt)}{b-C},\qquad
		\omega''=K^2\left(\frac{C}{b-C}+\frac{C^2-1}{(b-C)^2}\right),\\
		(p-1)\omega''+h\omega'+\frac{n-p}2(\omega')^2
		&=c_p K^2\left(\frac{2C}{b-C}+\frac{C^2-1}{(b-C)^2}\right)
		=c_pK^2(\rho^2-1).
	\end{align*}
	At $t=v$ equation \eqref{normal} becomes
	\begin{align}\label{defectball}
		&\rho^2\left(A_{\widetilde g}^{(p)}
		(\widetilde\nu,\widetilde\nu)+c_pK^2\right)
		-A_g^{(p)}(\nu,\nu)-c_pK^2\notag\\
		&\qquad=c_pK^2(\rho^2-1)(1-w)
		-\frac{K\sinh(Kt)}{b-C}B(t)(w^{1-p/2}-w).
	\end{align}
	For $1<p\le2$, concavity gives $w^{1-p/2}-w\le(p/2)(1-w)$.
	By Lemma~\ref{fluxlower}, $B(t)<nK/\tanh(Kt)$ for every $t>0$.
	Finally
	\[
		(\rho^2-1)\frac{b-C}{C}
		=2+\frac{C^2-1}{C(b-C)}>2,\qquad
		2c_p-\frac{np}2=\frac{(n-2)(2-p)}2\ge0.
	\]
	It follows that the coefficient
	$c_pK^2(\rho^2-1)-pK\sinh(Kt)B(t)/(2(b-C))$ is strictly
	positive. This proves \eqref{hypball} with equality precisely
	when $w=1$. The absolute bound follows from \eqref{E}.

	Let $p>2$, $sH'/H$ be positive and nonincreasing, and $0<t<T$.
	By Lemma~\ref{allslopes}
	there are regular points of radial solutions on $\mathbb H^n_{-K^2}$
	with $u=U(t)$ and $w\downarrow0$. The right side of
	\eqref{defectball} tends to $-\infty$ since $B(t)>0$ and
	$1-p/2<0$. This proves the failure of a finite lower bound.

	Since $\rho(t)\ge\rho(0)>0$ and $\rho(t)\sim1/(K(T-t))$ as
	$t\uparrow T$, the $1$-Lipschitz bound for $v$ implies
	\[
		\operatorname{Length}_{\widetilde g}(\gamma)
		\ge\left|\int_{v(\gamma(0))}^{v(\gamma(1))}\rho(t)\,\dd t\right|.
	\]
	Thus a Cauchy sequence in a component cannot tend to $v=T$,
	and completeness follows as in Theorem~\ref{green}. On the model
	set
	\[
		\tanh(K\widetilde t/2)=\frac{\tanh(Kt/2)}{\tanh(KT/2)}.
	\]
	Direct differentiation gives $\dd\widetilde t=\rho\,\dd t$ and
	$S_K(\widetilde t)=\rho S_K(t)$, with
	$\widetilde t\to\infty$ as $t\uparrow T$. This proves the last
	assertion.
\end{proof}

\medskip
\noindent\textbf{AI assistance.}
The authors independently formulated the research questions,
developed the initial approach and worked out several key calculations
in detail. They used OpenAI's ChatGPT and Codex primarily to draft
and revise the manuscript and to check parts of the proofs. These
tools also helped with symbolic calculations and literature searches.
In deriving some of the conformal curvature comparisons in
Section~\ref{geometry}, the authors drew on suggestions from these
tools. The authors take full responsibility for the content of the paper.

\begingroup
\small\linespread{1}\selectfont
Jian-Hua Hao \\
\emph{E-mail:} haojianhua@sxu.edu.cn\\
School of Mathematics and  Statistics, Shanxi University, Taiyuan, 030006, Shanxi, China.

Yu-Zhao Wang\\
\emph{E-mail:} wangyuzhao@sxu.edu.cn\\
School of Mathematics and  Statistics, Shanxi University, Taiyuan, 030006, Shanxi, China 

\par\endgroup

\end{document}